\documentclass[reqno,11pt]{amsart}
\usepackage{amsmath,amssymb,mathrsfs,amsthm,amsfonts}
\usepackage[inline]{enumitem}
\usepackage[dvipsnames]{xcolor}
\usepackage{hyperref}
\usepackage[percent]{overpic}
\usepackage{comment}
\usepackage{stmaryrd}
\usepackage{algorithm}
\usepackage{algorithmic}
\usepackage{pgfplots}
\usepackage{subcaption}
\usepackage{tikz}
\usetikzlibrary{calc}
\usetikzlibrary{arrows.meta,backgrounds}
\usepackage{multirow,array,longtable,booktabs}
\usetikzlibrary{arrows}
\usetikzlibrary{shapes.multipart}

\hypersetup{
	colorlinks=true, linkcolor=blue,
	citecolor=ForestGreen
}
\usepackage[paper=letterpaper,margin=1in]{geometry}
\DeclareMathAlphabet{\mathpzc}{OT1}{pzc}{m}{it}

\newtheorem{theorem}{Theorem}[section]
\newtheorem{lemma}[theorem]{Lemma}

\newtheorem{proposition}[theorem]{Proposition}
\newtheorem{corollary}[theorem]{Corollary}
\theoremstyle{definition}
\newtheorem{definition}[theorem]{Definition}

\newtheorem{assumption}[theorem]{Assumption}
\newtheorem{remark}[theorem]{Remark}
\numberwithin{equation}{section}
\allowdisplaybreaks
\usepackage{acronym}

\acrodef{KPZ}{Kardar--Parisi--Zhang}
\acrodef{SHE}{Stochastic Heat Equation}
\acrodef{LDP}{Large Deviation Principle}

\renewcommand{\Pr}{\mathbb{P}}
\newcommand{\bi}{i_1}
\newcommand{\bj}{i_2}

\newcommand{\Ex}{\mathbb{E}}
\newcommand{\ind}{\mathbf{1}}	

\makeatletter

\newcommand{\mbf}{\mathbf}
\newcommand{\cl}{\mathcal{L}}

\newcommand{\R}{\mathbb{R}} 
\newcommand{\e}{\varepsilon}
\newcommand{\calZ}{\mathcal{Z}}

\renewcommand{\hat}{\widehat}
\newcommand{\til}{\widetilde}
\renewcommand{\bar}{\overline}

\usepackage{graphicx}
\pgfplotsset{compat=1.18}

\title[HSKPZ equation in the bulk]{Half-space KPZ equation in the bulk}

\author[S.\ Das]{Sayan Das}
\address{S.\ Das,
	Department of Mathematics, Vanderbilt University,
	\newline\hphantom{\quad \ \ S. Das}
	1408 Stevenson Center, Nashville, TN 37240, USA
}
\email{sayan.das@columbia.edu}

\author[J.\ He]{Jimmy He}
\address{J.\ He,
	Department of Mathematics, Ohio State University,
	\newline\hphantom{\quad \ \ J. He}
	231 W 18th Ave, Columbus, OH 43210, USA
}
\email{he.2673@osu.edu}

\author[R.\ Tao]{Ran Tao}
\address{R.\ Tao,
	Max Planck Institute for Mathematics in the Sciences,
	\newline\hphantom{\quad \ \ R. Tao}
	Inselstraße 22, 04103 Leipzig, Germany
}
\email{ran.tao@mis.mpg.de}

\begin{document}
	\begin{abstract} We consider the half-space KPZ equation on $\mathbb{R}_{\ge 0}$ with narrow wedge initial data and a Neumann boundary condition with parameter $\alpha\in \mathbb{R}$. We study the associated KPZ sheet when the starting and ending positions are both in $O(T^{2/3})$ of $\beta_TT^{2/3}$ where $\beta_T\to \infty$ as $T\to \infty$. We show that when $\alpha =\mu_TT^{-1/3}$ and $\max\{-\mu_T,0\}/\beta_T \to 0$, the rescaled half-space KPZ sheet converges in distribution to the full-space directed landscape. The condition $\max\{-\mu_T,0\}/\beta_T \to 0$ is sharp. We show that when $\mu_T=-c\beta_T$, with $c>0$ fixed, the one-point fluctuations transition from GUE Tracy-Widom to Gaussian  as the rescaled length of the polymer crosses $4/c$. Our main contribution is to show how shift invariance of the model can be combined with path-crossing inequalities to establish these bulk limit results.
            \end{abstract}
	
	
	\maketitle
	{
		}

\section{Introduction and main results}

\subsection{Background} The half-space Kardar--Parisi--Zhang (HSKPZ) equation is the stochastic PDE
\begin{equation}
    \label{halfkpz}
    \begin{aligned}
    & \partial_t \mathcal{H} = \frac12\partial_{xx}\mathcal{H}+\frac12(\partial_x \mathcal{H})^2+\xi, \qquad \mathcal{H}=\mathcal{H}(x,t), \qquad (x,t)\in \mathbb{R}_{\ge 0}\times (0,\infty),
\end{aligned}
\end{equation}
subject to Neumann boundary condition with parameter $\alpha\in \R$:
\begin{align}\label{bdy}
    \partial_x \mathcal{H}(x,t)\mid_{x=0}=\alpha.
\end{align}
Here $\xi(x,t)$ is a space-time white noise. The equation \eqref{halfkpz}-\eqref{bdy} is ill-posed. A standard workaround for this is to consider the Cole--Hopf
solution to the KPZ equation: It is given by $\mathcal{H}:=\log \mathcal{Z}$ where $\mathcal{Z}$ solves the half-space stochastic heat equation (HSSHE) with Robin boundary condition: 
\begin{equation*}
    \begin{aligned}
 & \partial_t\mathcal{Z}=\tfrac12\partial_{xx}\mathcal{Z}+\mathcal{Z}\cdot \xi, \\
   & \partial_x\mathcal{Z}(x,t)\mid_{x=0} = (\alpha-\tfrac12)\mathcal{Z}(0,t).
\end{aligned}
\end{equation*}
We work with narrow wedge initial data for HSKPZ, which corresponds to setting $\mathcal{Z}(x,0)= \delta(x)$, a Dirac delta mass at $0$. The well-posedness of HSSHE was studied in \cite{par19}, and in particular a mild solution of HSSHE under delta initial data exists, is unique under mild growth conditions, and is almost surely positive. This justifies the definition of $\mathcal{H} = \log \mathcal{Z}$ as a solution of the HSKPZ equation.

The HSKPZ equation is a prototypical model for random interface growth in the presence of a boundary \cite{kar85}. The equation has a polymer interpretation as the logarithm of the point-to-point partition function of a continuum directed polymer on $[0,\infty)$. The parameter $\alpha$ governs the interaction of the polymer with the boundary at the origin, with smaller values of $\alpha$ favoring boundary visits. In our parametrization, the depinning transition predicted by Kardar~\cite{kar85} occurs at $\alpha=0$, which separates the bound phase $\alpha<0$ from the unbound phase $\alpha>0$.

In recent years, there has been a flurry of activity in understanding the long time behavior of the HSKPZ equation. \cite{ims22} established the depinning transition for $\mathcal{H}(0,t)$ by identifying its limiting fluctuations in all regimes. \cite{ds25} subsequently studied the spatial process $\mathcal{H}(\cdot,t)$ by constructing a Gibbsian line ensemble whose top curve has the law of HSKPZ equation at time $t$. In particular, they proved tightness of the line ensemble near the boundary under KPZ scaling when $\alpha \ge 0$. Their line ensemble construction exploits the geometric RSK correspondence for symmetrized polymers starting at the origin.

A natural next question concerns the scaling limit of the HSKPZ sheet when both the starting and ending space-time points vary. In full space, the RSK correspondence played a central role in the construction of the directed landscape~\cite{dov}, and ~\cite{wu} used its geometric version to prove convergence of the rescaled KPZ sheet to this landscape. In half-space, the lack of spatial translation invariance and the more complicated exact formulas make a direct extension of this approach difficult. When the narrow wedge is centered in the interior, it is unclear whether geometric RSK yields an analogous Gibbsian line ensemble. Recently, Dauvergne and Zhang~\cite{dauvergne2026directed} constructed the half-space directed landscape by a different route, using a characterization in terms of the half-space KPZ fixed point. For the HSKPZ equation, convergence to this fixed point from a suitable class of initial data remains open.

In this paper we initiate the study of the HSKPZ sheet. We take a different approach, based on shift invariance and path-crossing inequalities, to study the HSKPZ sheet when both spatial endpoints lie in a common bulk window far from the boundary on the $T^{2/3}$ scale. We give a sharp condition on the boundary parameter under which the rescaled sheet converges to the full-space directed landscape.

\subsection{Main results} We introduce the half-space KPZ sheet and the full-space directed landscape.
\begin{definition}[Half-space KPZ sheet] Fix $\alpha\in \mathbb{R}$. Let $\xi$ be a space-time white noise on $\mathbb{R}^2$. For each $(x,s)\in \mathbb{R}_{\ge 0}\times \mathbb{R}$, let $\mathcal{Z}_{\alpha}(x,s;y,t)$ be the  solution to the stochastic heat equation
\begin{align*}
\partial_t\mathcal{Z}_{\alpha}(x,s;y,t)=\tfrac12\partial_{yy}\mathcal{Z}_{\alpha}(x,s;y,t)+\mathcal{Z}_{\alpha}(x,s;y,t)\,\xi(y,t), \quad \text{for } y\ge 0, t>s,
\end{align*}
with Robin boundary condition $\partial_y\mathcal{Z}_{\alpha}(x,s;y,t)|_{y=0}=(\alpha-\frac12)\mathcal{Z}_{\alpha}(x,s;0,t)$ and Dirac-delta initial condition  $\mathcal{Z}_{\alpha}(x,s;y,s)=\delta(y-x)$. Here the product is interpreted in the It\^o sense, and the solution   $\mathcal{Z}_{\alpha}(x,s;y,t)$ is strictly positive for all $x,y \ge 0$ and $s<t$ (\cite[Proposition 2.7(iii)]{gt24}). We define the half-space KPZ sheet as
\begin{align*}
    \mathcal{H}_{\alpha}(x,s;y,t):=\log \mathcal{Z}_{\alpha}(x,s;y,t).
\end{align*}
We write $\mathcal{H}_\alpha(x,t):=\mathcal{H}_{\alpha}(0,0;x,t)$ and $\mathcal{Z}_\alpha(x,t):=\mathcal{Z}_{\alpha}(0,0;x,t)$.
\end{definition}

\begin{definition}[Full-space Directed Landscape] \label{def:dl} Let $\R^4_{\uparrow}:=\{(x,s;y,t)\in \R^4: s<t\}$. The directed landscape is a random continuous function $\cl :\R^4_{\uparrow}\to \R$ satisfying the metric composition law
		\begin{align*}
			\cl(x,s;y,t)=\sup_{z\in \R} \left\{\cl(x,s;z,r)+\cl(z,r;y,t) \right\}, \mbox{ for all } (x,s;y,t)\in \R^4_{\uparrow}, \ r\in (s,t),
		\end{align*}
		with the property that $\cl(\cdot,t_i;\cdot,t_i+s_i^3)$ are independent for any set of disjoint intervals $(t_i,t_i+s_i^3)$ and as a function in $x,y$, $\cl(x,t;y,t+s^3)\stackrel{d}{=}s\cdot\mathcal{S}(x/s^2,y/s^2)$, where $\mathcal{S}(\cdot,\cdot)$ is a parabolic Airy sheet (see Definition 1.2 in \cite{dov} for definition of parabolic Airy sheet). The marginal of parabolic Airy sheet satisfies $\mathcal{S}(0,x)\stackrel{d}{=}\mathcal{A}(x)-x^2$ where $\mathcal{A}(x)$ is the stationary $\operatorname{Airy}_2$ process constructed in \cite{ps02}.
	\end{definition}

Our first main result shows that the  half-space KPZ sheet $\mathcal{H}_{\alpha}$ converges to the above full-space directed landscape in the bulk.

\begin{theorem}\label{main.t} 
For each $T>0$, suppose $\beta_T>0, \mu_T\in \mathbb{R}$ are deterministic numbers. Suppose $\beta_T \to \infty$ and $\max\{-\mu_T,0\}/\beta_T \to 0$ as $T\to \infty$. For each $T>0$, let $e_T : \mathbb{R}_{\uparrow}^4 \to \mathbb{R}_{\uparrow}^4$ be the KPZ scaling on the space-time window defined as
\begin{align}\label{etk}
    e_T(x,s;y,t):=(\beta_TT^{2/3}+x2^{1/3}T^{2/3},Ts;\beta_TT^{2/3}+y2^{1/3}T^{2/3},Tt).
\end{align}
For each $T>0$, consider the half-space KPZ sheet $\mathcal{H}$ with  Neumann parameter $\mu_TT^{-1/3}$. Then 
\begin{align}
\label{eq:conv}2^{1/3}T^{-1/3}\left[\mathcal{H}_{\mu_TT^{-1/3}}\big(e_T(x,s;y,t)\big)+\frac{T(t-s)}{24}\right] \stackrel{d}{\to} \mathcal{L}(x,s;y,t)
\end{align}
in the topology of uniform convergence on compact sets of $\mathbb{R}_\uparrow^4$. 
\end{theorem}
Note that for all large enough $T$, $\mathcal{H}_{\mu_TT^{-1/3}}\big(e_T(x,s;y,t)\big)$ is well defined as $e_T(x,s;y,t) \in (\mathbb{R}_{\ge 0}\times \mathbb{R})^2 \cap \mathbb{R}_{\uparrow}^4$ for all large enough $T$.

The condition $\max\{-\mu_T,0\}/\beta_T \to 0$  in the above theorem is sharp. Our next result shows that when $\mu_T=-c\beta_T$, there is a phase transition based on the length of the rescaled polymer.

\begin{theorem}\label{thm:2} Fix $c>0$. For each $T>0$, suppose $\beta_T>0$ with $\beta_T \to \infty$  as $T\to \infty$. Let
\begin{align*}
    X_T(t):=T^{-1/3}\left[\mathcal{H}_{-c\beta_T T^{-1/3}}\big(\beta_TT^{2/3},0;\beta_TT^{2/3},Tt\big)+\frac{Tt}{24}\right].
\end{align*}
\begin{enumerate}[leftmargin=20pt]
    \item[(a)] When $0<t<\frac{4}{c}$ is fixed, $X_T(t) \stackrel{d}{\to} (t/2)^{1/3}\operatorname{TW}_{\operatorname{GUE}}$ where $\operatorname{TW}_{\operatorname{GUE}}$ is a GUE Tracy-Widom distributed random variable \cite{tw}.
    \item[(b)] When $t>\frac{4}{c}$ is fixed,
    \begin{align*}
        \frac{X_T(t)-\frac{c}{2}\beta_T^2(ct-4)}{\sqrt{(tc-2)\beta_T}} \stackrel{d}{\to} N(0,1).
    \end{align*}
In particular $X_T(t) \stackrel{p}{\to} +\infty$.
    \item[(c)] If $\beta_T^{3/2}(t_T-4/c)\to \kappa \in \mathbb{R}$, then $X_T(t_T)/\sqrt{2\beta_T} \stackrel{d}{\to} \max\left\{Z,0\right\}$ where $Z \sim N\big(\frac{c^2\kappa}{2\sqrt{2}},1\big)$.
\end{enumerate}    
\end{theorem}

\begin{figure}[h!]
    \centering
    \includegraphics[width=0.75\linewidth]{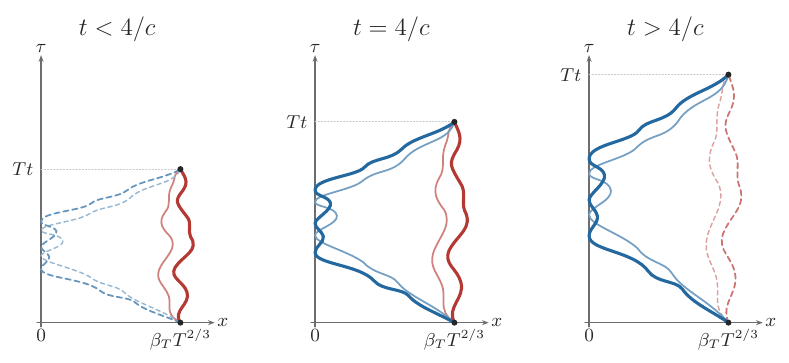}
    \caption{Red paths avoid the boundary and blue paths take a detour and visit the boundary. When $t<4/c$, the detours are costly; the avoiding paths dominate in the partition function. When $t>4/c$, the boundary touching paths dominates. When $t=4/c$, each family asymptotically dominates with probability $1/2$.}
    \label{fig:placeholder4}
\end{figure}

We refer to Figure \ref{fig:placeholder4} and its caption for a geometric description of Theorem \ref{thm:2}.

The above theorems give a fairly complete scaling limit characterization for the HSKPZ equation in the bulk. 

Our work is closely related to \cite{zhang} which proved  both bulk convergence and the corresponding phase transition for half-space exponential LPP, as well as an analogue of Theorem~\ref{main.t} for the HSLG polymer. In Section \ref{sec:pfidea}, we explain how our proof relates to \cite{zhang} and where the two arguments differ.

\subsection{Related works} Our results follow a series of works on scaling limits of half-space models. 

The first fluctuation type result for half-space models is due to Baik and Rains~\cite{br1,br01,br3}, who established one-point fluctuation results at the boundary for half-space geometric last passage percolation (LPP), a discrete model at zero temperature. Multi-point fluctuations were subsequently studied in~\cite{sis}, and analogous results for half-space exponential LPP were proved in~\cite{bbcs0,bbcs} using Pfaffian Schur processes. More recently, Pfaffian formulas have been combined with line ensemble methods to establish scaling limits for entire line ensembles in the Geometric LPP model~\cite{halfairy,zhou,dzhou,dsy26,ddy26}.

On the other hand, polymer models lack Pfaffian structures and are harder to analyze. For the half-space log-gamma (HSLG) polymer, the first rigorous proof of the depinning transition appeared in~\cite{bw22}, where the authors identified the fluctuations of the point-to-line free energy, including the BBP phase transition~\cite{bbap}. For the point-to-point free energy on the diagonal, the limiting fluctuations and the associated Baik--Rains phase transition were conjectured in~\cite{hbigmac} on the basis of a formal steepest descent analysis of formulas from half-space Macdonald processes. Imamura, Mucciconi, and Sasamoto~\cite{ims22} proved this conjecture by relating the half-space polymer to a free-boundary Schur process. The Baik--Rains phase transition has also been proved for half-space ASEP and the half-space six-vertex model~\cite{he2}.

The study of half-space Gibbsian line ensembles began in~\cite{half1}, where the authors constructed the HSLG line ensemble and proved tightness of the free energy process under 1:2:3 scaling. This line ensemble was subsequently used to study the HSLG polymer in the bound phase~\cite{dz23} (see also \cite{vic}). For the HSKPZ equation, the first author and Serio~\cite{ds25} constructed the corresponding line ensemble and proved its tightness near the boundary under 1:2:3 scaling for each fixed $\alpha\geq 0$. The HSKPZ equation can also be obtained as a scaling limit of the weakly asymmetric simple exclusion process (WASEP) in half-space, or studied directly from the stochastic PDE perspective. This has yielded a plethora of new results in both the mathematics \cite{hai,cs1, bbcw, hbigmac, par19, barraquand2023stationary,ims22,gt24,yang} and physics literature \cite{gld,bbc,ito,de,kr,bkld2,bld1,bkld}.

Very recently, at the level of the four-parameter scaling limit, Dauvergne and Zhang~\cite{dauvergne2026directed}  constructed the half-space directed landscape as the scaling limit of half-space exponential LPP. Using  scaling limit of half-space TASEP with general initial data from \cite{zhang2}, they develop a characterization in terms of the half-space KPZ fixed point. In our convention, when $\beta_T=O(1)$ and $\mu_T=O(1)$, we expect to get the half-space directed landscape as scaling limit for the HSKPZ sheet. However, proving convergence in this regime remains beyond the reach of our methods. The convergence to half-space directed landscape was recently extended to inhomogeneous half-space Exponential LPP in \cite{ferrari2026half}.  Besides, \cite{ferrari2026half} also studied some regimes that is different from what we consider here,  when the   diagonal contribution is  diminishing and established convergence of the last passage times  to Airy$_2$ process in such regimes. An alternative route to access half-space directed landscape in the critical case (corresponds to $\mu_T=0$) was recently proposed in \cite{syed26}.

\subsection{Proof ideas} \label{sec:pfidea} In this section we explain the key ideas of the proof. We first work with the discrete log-gamma polymer and then pass to the continuum by taking the intermediate disorder limit. For ease of exposition, we present the outline directly in terms of the continuum polymer.

\begin{figure}
    \centering
    \includegraphics[width=1\linewidth]{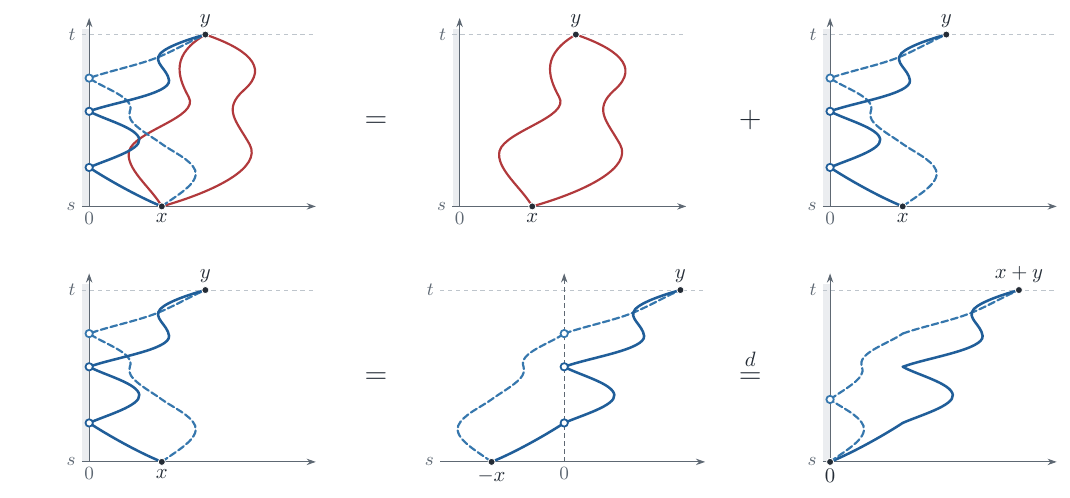}
    \caption{\textbf{Top panels}: The half-space paths can be decomposed into paths avoiding the boundary (red paths) and paths touching the boundary (blue paths). \textbf{Bottom panels}: By reflection principle, the blue paths can be viewed as paths from $(-x,s)$ to $(y,t)$ in symmetrized noise environment. Finally by shift invariance, the corresponding partition function is equal in distribution to the one corresponding to $(0,s)$ to $(x+y,t)$.}
    \label{fig:1}
\end{figure}

\medskip

By the Feynman-Kac formula, the half-space SHE
$\mathcal{Z}_{\alpha}^H(x,s;y,t)$ is the partition function of a continuum directed polymer on the half-line from $(x,s)$ to $(y,t)$. For $x,y>0$, each path either avoids the boundary or touches it at least once, as illustrated in Figure~\ref{fig:1}. The paths that avoid the boundary contribute the Dirichlet partition function: $\mathcal{Z}^D(x,s;y,t)$. We write $\mathcal{T}_{\alpha}:=\mathcal{Z}_{\alpha}^H-\mathcal{Z}^D$ for the contribution from paths that touch the boundary. Taking logarithms and noting that in the asymptotics we study, the behavior becomes close to a zero-temperature model, we have that
\begin{equation*}
    \log \mathcal{Z}_{\alpha}^H\approx \max\left(\log \mathcal{Z}^D,\log \mathcal{T}_{\alpha}\right).
\end{equation*}
Both Theorems \ref{main.t} and \ref{thm:2} ultimately follow from this decomposition. 

Let us first explain where the full space directed landscape and phase transition come from. Since we are working far from the boundary, the asymptotic behavior of $\mathcal{Z}^D$ is the same as that of the full space SHE, explaining the appearance of the full-space directed landscape. Theorem \ref{main.t} then follows by showing that $\mathcal{T}_{\alpha}$ is much smaller than $\mathcal{Z}^D$. The phase transition in Theorem \ref{thm:2} arises due to a competition of scales between $\mathcal{Z}^D$ and $\mathcal{T}_{\alpha}$, with $\mathcal{Z}^D$ leading to Tracy--Widom GUE fluctuations, and $\mathcal{T}_{\alpha}$ leading to Gaussian fluctuations. Exactly at the critical point, the first order behavior is the same, but the scale of fluctuations of $\mathcal{Z}^D$ is smaller, leading to the maximum of a Gaussian and $0$.

Next, let us explain how we study the touching paths. We extend the environment across the boundary by reflection. Given a path that touches the boundary, we reflect the segment up to its first boundary visit. The resulting path runs from $(-x,s)$ to $(y,t)$ in the symmetrized environment. In the discrete polymer, summing over the possible reflections of the excursions between successive boundary visits shows that, with our normalization of the diagonal weights (see \eqref{eq:def_weights}), the total weight of the touching paths equals twice the corresponding symmetrized partition function (see \eqref{exeq}). These symmetrized partition functions, which cross the boundary, satisfy certain distributional equalities via shift invariance. Indeed, by shift invariance (Proposition \ref{shiftinv}) this is equal in distribution to the half-space partition function from $(0,s)$ to $(x+y,t)$. We may then use results from HSKPZ spatial process \cite{ds25} to show that the overall contribution from the touching paths is small. The non touching paths can be controlled using full-space polymer path estimates from \cite{das2024polymer}.

\medskip

For the discrete log-gamma polymer, \cite{zhang}
bounds the touching contribution by summing over the possible pairs of diagonal sites at which a path first and last visits the diagonal. This step crucially relies on the discreteness of the lattice. We use shift invariance to estimate the entire
touching contribution directly. The shift invariance result for the half-space log-gamma polymer was recently proven in \cite{lou}, with similar results for related models in \cite{he1}. We extend it to the HSKPZ equation via an intermediate disorder limit. Shift invariance plays a crucial role in identifying the limiting law in Theorem~\ref{thm:2}.

\begin{figure}
    \centering
    \includegraphics[width=0.75\linewidth]{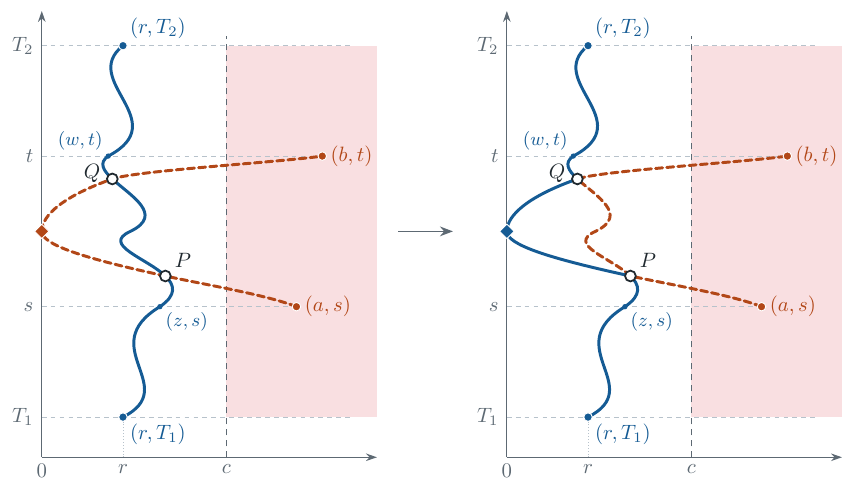}
    \caption{Left panel shows a boundary avoiding path from $(r,T_1)$ to $(r,T_2)$ (blue) and a boundary touching path from $(a,s)$ to $(b,t)$ (red). Because of the locations of the points the paths must cross at least twice. Exchanging the segments, we obtain a boundary touching path from $(r,T_1)$ to $(r,T_2)$ (blue) and a boundary avoiding path from $(a,s)$ to $(b,t)$ (red) shown in the right panel. {It is  clear that such blue paths  form a subset of all boundary touching paths from $(r,T_1)$ to $(r,T_2)$. Similarly, such red    paths form a subset of all boundary avoiding path from $(a,s)$ to $(b,t)$.}}
    \label{fig:stwi}
\end{figure}

A second important ingredient in the proof of Theorem \ref{main.t} is a path crossing inequality. To obtain process-level convergence, we need uniform control over both spatial endpoints and both times. Fix $0<r<c$ and $T_1<T_2$, and consider a reference path from $(r,T_1)$ to $(r,T_2)$ that stays in the strip $(0,c)$. Suppose a path from $(a,s)$ to $(b,t)$ touches the boundary, where $a,b\ge c$ and $T_1<s<t<T_2$. It must cross the reference path on its way to the boundary and again on its way back. Exchanging the segments between the first and last crossings transfers the boundary visits to the reference path, as illustrated in Figure~\ref{fig:stwi}. Write $u=(r,T_1;r,T_2)$, and let $\mathcal{Z}_{(0,c)}(u)$ denote the partition function of reference paths that stay in $(0,c)$ throughout. The comparison suggested by Figure~\ref{fig:stwi} is
\begin{align*}
    \sup_{\substack{a,b\ge c\\ T_1<s<t<T_2}}
    \frac{\mathcal{T}_{\alpha}(a,s;b,t)}
         {\mathcal{Z}^D(a,s;b,t)} \le \frac{\mathcal{T}_{\alpha}(u)}{\mathcal{Z}_{(0,c)}(u)}.
\end{align*}
 For technical reasons, the actual proof follows by proving a similar crossing inequality first for discrete paths at fixed times. After passing to the continuum, we use the composition law for the SHE kernels to obtain the above bound.

\subsection*{Outline} The rest of the paper is organized as follows. In Section \ref{sec:jtconv}, we prove joint convergence of discrete log-gamma polymer partition functions to their continuum counterparts and establish continuity and monotonicity properties of continuum partition functions. In Section \ref{sec:tight} we prove two one-point fluctuation estimates for the rescaled half-space KPZ equation away from the boundary. In Section \ref{sec:pathcr}, we use path crossing inequalities to produce a uniform comparison for partition functions. Finally in Section \ref{sec:prf}, we establish a shift invariance result for half-space SHE and combine it with results from preceding sections to prove our main theorems.

\subsection*{Acknowledgements} 
The authors thank Duncan Dauvergne, Yunhao Lou, and Lingfu Zhang, for letting us know about Lou's work \cite{lou}. We thank Alex Dunlap for useful conversations. 
JH was partially supported by NSF grant DMS-2451487, and access to OpenAI models through the ChatGPT for Academic Researchers program.
RT acknowledges the National Science Foundation under Grant No.~DMS-1928930 for the residency at the Simons Laufer Mathematical Sciences Institute in Berkeley, California, during the Fall semester  of 2025.

\subsection*{AI disclosure} The project was initiated in Fall 2025. The idea of using shift invariance and path crossing inequality was developed by the authors back in 2025. In later stages, the authors used AI to assist with editing the manuscript, performing some computations, creating figures, checking arguments, and autoformalization. The authors take full responsibility for the mathematical content and correctness of this paper.

\subsection*{Lean Formalization} The results of this paper have been formalized in Lean 4. The formalization is available at \url{https://github.com/sayan-pq/hskpz_bulk} and was produced using ChatGPT 6.2 Sol (xHigh). In the lean formalization task, SD benefited from access to a GPT Pro200 seat provided by Ivan Corwin as part of OpenAI’s support for researchers affiliated with the Simons Foundation, and in particular in relation to the Targeted Simons Research Group on Universality of Integrable Systems.

\section{Joint convergence of discrete polymers} \label{sec:jtconv}

In this section, we establish convergence of discrete polymers on various domains to their continuum counterparts. Convergence in full-space and half-space has been studied in \cite{akq} and \cite{barraquand2023stationary,wu0} respectively. Here we need joint convergence of the full-space, Dirichlet, and Robin partition functions driven by a common noise.

We begin by introducing the discrete log-gamma polymer model. Fix any $p,q\in \mathbb{Z}^2$. An upright path $\pi$ from $p$ to $q$ is an ordered tuple of lattice points $\pi =(\pi_1, \pi_2, \ldots , \pi_n)$ for some $n\ge 1$ such that $\pi_1=p$, $\pi_n=q$, and $\pi_i-\pi_{i-1} \in \{(0,1),(1,0)\}$ for all $2\le i\le n$. For any collection of non-negative weights $\omega=(\omega_{i,j})_{i,j\in \mathbb{Z}}$ we define the polymer partition function
\begin{align*}
Z(p;q;\omega) = \sum_{\pi : p\to q} \prod_{(i,j)\in \pi} \omega_{i,j}
\end{align*}
where the sum is over all upright paths $\pi$ from $p$ to $q$. If there is no upright path from $p$ to $q$, we set $Z(p;q;\omega)=0$. 

Fix $\theta>0$ and first take a finite $\alpha \in (-\theta,\infty)$. Let $\mathbf{W}^{\mathsf{full}}=(W_{i,j})_{i,j\in \mathbb{Z}}$ be a collection of i.i.d. random variables distributed as inverse gamma distribution with parameter $2\theta$. Let $(U_i)_{i\in\mathbb{Z}}$ be another collection of i.i.d. random variables, independent from $\mathbf{W}^{\mathsf{full}}$, distributed as $\operatorname{Unif}(0,1)$. Define $W_i^{\circ}(\alpha)=F_{\alpha+\theta}^{-1}(U_i)$ where $F_{\alpha+\theta}$ is the CDF of  inverse gamma distribution with parameter $\alpha+\theta$. We suppress $\alpha$ in $W_i^\circ$. Thus $(W_i^{\circ})_{i \in \mathbb{Z}}$ is a collection of i.i.d. random variables distributed as inverse gamma distribution with parameter $\alpha+\theta$. 
When $\alpha=\infty$, we put $W_i^{\circ} \equiv 0$, {which can be understood as imposing a Dirichlet boundary condition.}  Define two further collections of random weights $\mathbf{W}^{\alpha;\mathsf{half}}=(W_{i,j}^{\mathsf{half}})_{i,j\in \mathbb{Z}}, \mathbf{W}^{\mathsf{sym}}=(W_{i,j}^{\mathsf{sym}})_{i,j\in \mathbb{Z}}$ as follows:
\begin{align}\label{eq:def_weights}
W_{i,j}^{\mathsf{half}} = \begin{cases} W_{i,j} & i>j \\ W_{i}^{\circ} & i=j \\ 0 & i<j \end{cases}, \qquad  W_{i,j}^{\mathsf{sym}} = \begin{cases} W_{i,j} & i>j \\ 2^{-1}W_{i}^{\circ} & i=j \\ W_{j,i} & i<j \end{cases}.
\end{align}
We write $Z^F(p;q):=Z(p;q;\mathbf{W}^{\mathsf{full}}), Z^{H_{\alpha}}(p;q):=Z(p;q;\mathbf{W}^{\alpha;\mathsf{half}})$ for the full-space and half-space log-gamma partition functions. We set $Z^D(p;q):=Z^{H_{\infty}}(p;q)$ for the half-space log-gamma partition function with Dirichlet boundary condition. We write $Z^S(p;q):=Z(p;q;\mathbf{W}^{\mathsf{sym}})$ for the symmetrized log-gamma partition function. We shall often suppress $\alpha$ in $Z^{H_{\alpha}}$ and simply write $Z^H$.

Geometric RSK correspondence and Whittaker processes lead to exact formulas, distributional identities, and remarkable structures in full and half-space log-gamma polymers which have been utilized extensively in studying this particular discrete polymer model. We refer to \cite{bigmac,cosz,osz,nz,hbigmac,bz19b,bw22,bcd1,bcd2,bcr,barraquand2023stationary,half1,dz23,ds24} for various such works.

\medskip

We next introduce the continuum directed polymers. Let  $ \mathfrak{p}_t(x)= \frac{1}{\sqrt{2\pi t}}e^{-x^2/(2t)}$.  
For any $x,y \in \mathbb R, t>0$, we 
define $p_t^F(x,y):= \mathfrak{p}_t(y-x)$ 
as the  standard one-dimensional  heat kernel.
Similarly, for any $x,y \in \mathbb R_{\geq 0}, t>0$, and any $\alpha\in \mathbb R$, we denote $p_t^D(x,y)$  as the Dirichlet heat kernel, 
and $p_t^{H_{\alpha}}(x,y)$ as the Robin heat kernel with Robin boundary parameter $\alpha-\frac{1}{2}$. It is known that  
$p_t^D(x,y)=\mathfrak{p}_t(y-x)-\mathfrak{p}_t(y+x),$
and 
$$p_t^{H_{\alpha}}(x,y)=\mathfrak{p}_t(y-x)+\mathfrak{p}_t(y+x)-2\left(\alpha-\frac12\right)\int_0^\infty e^{-(\alpha-\frac12)w}\mathfrak{p}_t(x+y+w)dw.$$
  



    
    

Fix a space-time white noise $\xi$ on $\R^2$.
Let $O\in \{F,D\}\bigcup \{H_\alpha : \alpha\in \mathbb{R}\}$. Denote 
spatial domains $E^F=\R$ and $E^O=[0,\infty)$ for $O\neq F$. For  each $x \in E^O, s\in \mathbb R$, the following  mild formulation of the corresponding stochastic heat equation (SHE) 
\begin{align}\label{eq:mild_formulation}
\mathcal{Z}^O(x,s;y,t)=p_{t-s}^O(x,y)+\int_s^t\int_{E^O} p_{t-r}^O(z,y)\mathcal{Z}^O(x,s;z,r)\,\xi(dz,dr) \quad \text{for } y \in E^O, t>s
\end{align}
admits a unique adapted solution 
in the class of continuous functions on $E^O\times (s,\infty)$  under  a mild growth condition: for each terminal time $T>s$,
\begin{align}\label{eq:growth_condition}
\sup _{y \in E^O, t \in\left(s, T\right]}(t-s) \cdot \mathbb{E}\left[\mathcal{Z}^O( x,s ;y, t)^2\right]<\infty .
\end{align}
For $O=F$,  see \cite{akq2}. For $O\in \{H_\alpha \}$, see \cite{par19}.  Using that $0\leq p_t^D(x,y)\leq p_t^F(x,y)$, the proofs can also be  easily extended to cover $O=D$. (\cite{par2}  also gives a solution theory for half-space SHE with Dirichlet boundary condition, only that  the Dirac-delta initial condition is not covered there.)

Now $\mathcal{Z}^F(x,s;y,t)$  denotes the 
fundamental solution to full-space SHE  (with $\delta_x$ initial condition at time $s$); 
 $\mathcal{Z}^D(x,s;y,t)$ and $\mathcal{Z}^{H_{\alpha}}(x,s;y,t)$ 
denote the fundamental solutions to half-space SHE subject to Dirichlet boundary condition $\mathcal{Z}^D(x,s;0,t)=0$ and Robin boundary conditions $\partial_y\mathcal{Z}^{H_\alpha}(x,s;y,t)|_{y=0}=(\alpha-\frac12)\mathcal{Z}^{H_{\alpha}}(x,s;0,t)$ respectively. We shall often write $\mathcal{Z}_{\alpha}^H=\mathcal{Z}^{H_\alpha}$. 
We emphasize here that we use the same noise $\xi$ for all these SHEs.

We may iterate the mild formulation to get the chaos expansion for SHEs. We record this next.

Let $e=(x,s;y,t)$. Set ${K}_0^O(e)=p_{t-s}^O(x,y)$. For $k\ge 1$, $s<t_1<\cdots<t_k<t$ and $x_1,\cdots,x_k\in E^O$, let $(x_0,t_0)=(x,s)$ and $(x_{k+1},t_{k+1})=(y,t)$ and write
\begin{align}\label{ccha}
    K_k^O(e;\vec{x},\vec{t}):=\prod_{h=0}^k p_{t_{h+1}-t_h}^O(x_{h},x_{h+1}).
\end{align}
Extend $K_k^O$ by zero off the displayed space-time domain. Define $I_0(u)=u$ and for $k\in \mathbb{Z}_{\ge 1}$ set
\begin{align}\label{ctcha}
I_k(K_k^O(e;\cdot,\cdot))=\int_{s<t_1<\cdots<t_k<t}\int_{(E^O)^k} \prod_{h=0}^k p_{t_{h+1}-t_h}^O(x_{h},x_{h+1}) \prod_{h=1}^k \xi(dx_h,dt_h).
\end{align}
It is easy to see that $\sum_{k=0}^\infty I_k(K_k^O)$ converges and satisfies \eqref{eq:mild_formulation}--\eqref{eq:growth_condition}. By the uniqueness of the mild solutions, 
\begin{align*}
    \mathcal{Z}^O(x,s;y,t)=\sum_{k=0}^\infty I_k(K_k^O).
\end{align*}

We now state our joint convergence result. Fix $\alpha\in \mathbb{R}$ and set $\theta_N=\sqrt{N}+\frac12$. We shall choose these as parameters for the inverse Gamma weights in discrete polymers. Let $\Lambda=\{(i,j)\in \mathbb{Z}^2 : (i-j) \mbox{ is even}\}$. For $p=(p_1,p_2) \in \Lambda$, define the rescaling function
\begin{align}\label{iota}
    \iota_N(p)=\big((p_1-p_2)/\sqrt{N},(p_1+p_2)/N\big).
\end{align}
For $p=(p_1,p_2), q=(q_1,q_2) \in \Lambda$, and $O\in \{F,D\}\bigcup \{H_\alpha : \alpha\in \mathbb{R}\}$, define the rescaled partition functions
$$Z_N^O(p;q)=N^{1+(q_1+q_2-p_1-p_2)/2}Z^O(p,q).$$
Note that for each $\alpha\in \mathbb{R}$, for large enough $N$, $\alpha+\theta_N>0$. Thus $Z^{H_{\alpha}}$ is well defined.

\begin{theorem}\label{jtconv}Fix $m\in \mathbb{Z}_{\ge 1}$ and let $s_j<t_j$, $a_j,b_j\in \mathbb{R}$, $O_j\in \{F,D\}\bigcup \{H_\alpha : \alpha\in \mathbb{R}\}$ for $1\le j\le m$. We assume $a_j,b_j \ge 0$ when $O_j\neq F$. Recall the rescaling function \eqref{iota}. Let $\mathbb{R}^O=\{(x,s;y,t)\in \R^4 : x,y\in E^O, s<t\}$. Extend $Z_N^O$ on $\R^O$ by multi-linear interpolation on the endpoint of the mesh of \eqref{iota}.  Suppose $p_{j,N},q_{j,N}\in \Lambda$ such that $\iota_N(p_{j,N})\to(a_j,s_j)$ and $\iota_N(q_{j,N})\to(b_j,t_j)$. When $O_j\neq F$, we require the lattice endpoints to lie in $\{(i,j) : i\ge j\}$. We have the following joint finite dimensional convergence
\begin{align}\label{jtc}
\big(Z_N^{O_j}(p_{j,N};q_{j,N})\big)_{j=1}^m \stackrel{d}{\to} \big(\mathcal{Z}^{O_j}(a_j,s_j;b_j,t_j)\big)_{j=1}^m.
\end{align} 
All continuum partition functions use the same noise $\xi$. We also have
\begin{align}\label{jtc3}
\big(Z_N^{O_1},\ldots,Z_N^{O_m}\big) \stackrel{d}{\to} \big(\mathcal{Z}^{O_1},\ldots,\mathcal{Z}^{O_m}\big)
\end{align}
in the topology of uniform convergence on compact sets of $(\mathbb{R}^O)^m$.
\end{theorem}

\begin{remark} We do not make use of integrability of log-gamma polymers in the proof. Just like existing intermediate disorder results for polymers \cite{akq,barraquand2023stationary}, we expect the above theorem to hold for general polymers
\end{remark}

\begin{proof} The proof essentially  follows the approach of \cite{barraquand2023stationary} which in turn is adapted from \cite{akq}. We divide the proof into several steps.

\medskip

\noindent\textbf{Step 1. Reduction to random walk polymers.} In this step, we formulate the walk representation of the discrete polymers. Let us fix $p,q\in \Lambda$ with $q_1+q_2-p_1-p_2>0$. Set $\bi=p_1-p_2$ and $A=\alpha-\frac12$ in the Robin case.

Under $\mathbf{P}_{\bi}^F$, let $S$ be a simple symmetric random walk starting at $\bi$. Under $\mathbf{P}_{\bi}^D$, it is killed at first visit to zero. Under $\mathbf{P}_{\bi}^{H_{\alpha}}$ it is reflected at zero by taking $0\to 1$ with probability $1$.

Set $r=p_1+p_2$, $\ell=q_1+q_2-p_1-p_2$, and $\bj=q_1-q_2$, so that the walk starts at $\bi$ at time $r$ and is required to end at $\bj$ at time $r+\ell$. For $(v,z)\in \Lambda$, let 
\begin{align*}
    \omega_{v,z}^{(N)}:=\sqrt{2}N^{1/4}(2\sqrt{N}W_{(v+z)/2,(v-z)/2}-1), \quad X_v^{\alpha}:=\sqrt{N}W_{v/2}^\circ \ (\mbox{$v$ even}).
\end{align*}
$\omega^{(N)}$ are i.i.d.~mean zero and variance $\sigma_N^2:=2\sqrt{N}/(2\sqrt{N}-1) \to 1$. $X_v^{\alpha}$ has mean $m_N:=\sqrt{N}/(\sqrt{N}+A)$ and variance tending to zero. In particular $\sqrt{N}(1-m_N) \to A$. Let
\begin{align*}
    V^O(v,z):=1+\frac{N^{-1/4}}{\sqrt{2}}\omega_{v,z}^{(N)}
\end{align*}
at all full-space sites and positive half-line sites and let $V^{H_{\alpha}}(v,0):=X_v^{\alpha}$. Put $V^D(v,0)=1$ by convention. The killed walk gives zero mass to such an endpoint. Let $c_N^{H_{\alpha}}(0)=\sqrt{N}$ and $c_N^O(\bj)=\sqrt{N}/2$ in every other case. With these notations in place we define the key random walk partition function
\begin{align*}
    \hat{Z}_{N}^O(p;q):=c_N^O(\bj)\mathbf{E}_{\bi}^O\left[\ind_{S_{\ell}=\bj}\prod_{d=0}^{\ell-1} V^O(r+d,S_d)\right].
\end{align*}
We have 
\begin{align}\label{relate}
    Z_N^O(p;q)=\hat{Z}_N^O(p,q) \cdot V^O(r+\ell,\bj).
\end{align}
Let $\bar{Z}_N^{H_{\alpha}}$ be the analogue of $\hat{Z}_N^{H_{\alpha}}$ obtained by replacing $X_{v}^\alpha$ with $m_N=\mathbb{E}[X_v^\alpha]$. For convenience, set $\bar{Z}_N^{O}=\hat{Z}_N^O$ for $O\in \{F,D\}$. In the subsequent steps we shall show that
\begin{align}\label{jtc2}
\big(\bar Z_N^{O_j}(p_{j,N};q_{j,N})\big)_{j=1}^m \stackrel{d}{\to} \big(\mathcal{Z}^{O_j}(a_j,s_j;b_j,t_j)\big)_{j=1}^m.
\end{align}
It follows from the estimates in Section 5 of \cite{barraquand2023stationary} (see Eq.~(5.53) therein) that
$$\mathbb{E}\left[(\bar{Z}_N^{H_{\alpha}}(p_{j,N};q_{j,N})-\hat{Z}_N^{H_{\alpha}}(p_{j,N};q_{j,N}))^2\right] \to 0.$$ Thus \eqref{jtc2} implies the same for $\hat{Z}_N$. As $V^O$ has mean tending to $1$ and variance tending to zero, in view of \eqref{relate}, the above in turn implies \eqref{jtc}.

\medskip

\noindent\textbf{Step 2. Discrete chaos expansions.} In this step we shall provide the discrete chaos expansion for $\bar Z_N^O(p;q)$.  For $(v,z)\in \Lambda$, define the cell
$$C_{v,z}=[z/\sqrt{N},(z+2)/\sqrt{N})\times [v/N,(v+1)/N).$$
For a function $f \in L^2((\R^2)^k)$, let $\bar{f}(C_{\vec{v},\vec{z}})$ denote the average of $f$ on $C_{\vec{v},\vec{z}}:=C_{v_1,z_1}\times \cdots \times C_{v_k,z_k}$.
Define
\begin{align}\label{dtcha}
    I_{N,k}(f):=2^{k/2}N^{-3k/4}\sum_{\substack{(v_h,z_h)\in \Lambda \ 1\le h\le k \\ v_1<\cdots<v_k}} \bar{f}(C_{\vec{v},\vec{z}})\prod_{h=1}^k \omega_{v_h,z_h}^{(N)}.
\end{align}
Let $q_d(z)$ be the probability that a simple symmetric walk started at zero ends up at $z$ after $d$ steps. We define the transition masses in the different settings as
\begin{align*}
    \pi_{N,d}^F(x,y) & =q_{d}(y-x), \\
    \pi_{N,d}^D(x,y) & =q_{d}(y-x)-q_{d}(y+x), \quad x,y>0, \\
    \pi_{N,d}^{H_{\alpha}}(x,y) & =\mathbb{E}_x^{H_{\alpha}}\left[m_N^{\sum_{h=0}^{d-1} \ind_{S_h=0}}\ind_{S_d=y}\right], \quad x,y \ge 0.
\end{align*}
Set $\pi_{N,d}^D(x,y)=0$ if $x=0$ or $y=0$. Let $p_{N,d}^O(x,y)=c_N^O(y)\pi_{N,d}^O(x,y)$. 
For $k\in \mathbb{Z}_{\ge 1}$, $r\le v_1<\cdots<v_k<r+\ell$, put $(v_0,z_0)=(r,\bi)$ and $(v_{k+1},z_{k+1})=(r+\ell,\bj)$. On the product of cells $C_{\vec{v},\vec{z}}$ define
\begin{align}\label{dcha}
    P_{N,k}^O:=\prod_{h=0}^k p_{N,v_{h+1}-v_h}^O(z_h,z_{h+1}).
\end{align}
When $O\neq F$, we require $z_1,\ldots,z_k >0$. Note that the Robin walk may visit zero, but those visits carry the deterministic factor of $m_N$ in $\bar{Z}_N^{H_{\alpha}}$, so it contributes no noise mark. Set $P_{N,k}^O=0$ for every other cell and for $k>\ell$. For $k=0$, set $P_{N,0}^O=p_{N,\ell}^O(\bi,\bj)$ and $I_{N,0}(u)=u$. Under the above notations we have
\begin{align}\label{dchaosexp}
    \bar Z_N^O(p;q)=\sum_{k=0}^{\infty} I_{N,k}\big(P_{N,k}^O\big).
\end{align}

\medskip

\noindent\textbf{Step 3. Estimates for discrete chaos terms.} Let $e=(a,s;b,t)$. Take $(p;q)=(p_N;q_N)$ approaching $e$ under \eqref{iota}. Recall the discrete and continuum chaos terms from \eqref{dcha} and \eqref{ccha}. In this step we claim that for each $k \ge 0$ we have 
\begin{align}\label{crt}
    \left|\left|P_{N,k}^O-K_k^O(e;\cdot,\cdot)\right|\right|_2^2 \to 0, \quad \sup_{N\ge N_0} \left|\left|P_{N,k}^O\right|\right|_2^2 \le \frac{C^{k+1}}{\Gamma((k+1)/2)}
\end{align}
for some $C>0$ and $N_0\ge 1$ independent of $k$.
The $O=F$ case is quite standard; it follows from local central limit theorem and integral calculations, see Section 7 in \cite{CSZ17} and Section 6 and Appendix A in \cite{akq} for similar arguments. The case $O=H_{\alpha}$ can be adapted from \cite[Lemmas 5.7, 5.8]{barraquand2023stationary}. For $D$, we note from the expression of the kernels that $0\le P_{N,k}^D \le P_{N,k}^F$ and $P_{N,k}^D \to K_k^D(e)$ almost everywhere. This proves the second assertion in \eqref{crt} for the Dirichlet case. Since $0\le K_k^D \le K_k^F$, dominated convergence gives
\begin{align*}
    ||\min\{P_{N,k}^D,K_k^F(e)\}-K_k^D(e)||_2 \to 0, \qquad ||(P_{N,k}^D-K_k^F(e))_+||_2 \le ||P_{N,k}^F-K_k^F(e)||_2 \to 0.
\end{align*}
Adding the above two gives the $L^2$ convergence for Dirichlet case.

\medskip

\noindent\textbf{Step 4. Joint Convergence.} We now assemble the results from previous steps to conclude joint convergence. Recall $I_{N,k}$ from \eqref{dtcha} and the continuum kernel $K_{k}^O$ from \eqref{ccha}. We have that for all $N$ large enough, $\sum_{k\ge K}\sigma_N^{2k}\left|\left|K_k^{O_j}\right|\right|_2^2 \to 0$ as $K\to \infty$. Note that the collection $((\omega_{i,j}^{(N)})^2)_{i,j}$ is uniformly integrable as $\sup_{N \ge 3}\Ex[(\omega_{v,z}^{(N)})^4]<\infty$. Invoking a general convergence theorem \cite[Lemma 4.6]{akq} we see that
\begin{align}\label{las}
    \left(\sum_{k\ge 0} I_{N,k}(K_k^{O_j})\right)_{j=1}^m \stackrel{d}{\to} \left(\sum_{k\ge 0} I_{k}(K_k^{O_j})\right)_{j=1}^m=\big(\mathcal{Z}^{O_j}(a_j,s_j;b_j,t_j)\big)_{j=1}^m
\end{align}
where $I_k$s are continuum chaos terms defined in \eqref{ctcha}. Next, note that for deterministic $f,g$ and $k,\ell\ge 1$ we have
\begin{align*}
    \Ex\left[I_{N,k}(f)I_{N,\ell}(g)\right]=0 \ (k\neq \ell), \qquad \mathbb{E}\left[I_{N,k}(f)^2\right] \le \sigma_N^{2k}||f||_2^2.
\end{align*}
Using the discrete chaos expansion for $\bar{Z}_N^{O_j}$ from \eqref{dchaosexp}, by the above orthogonality and estimates we get
\begin{align*}
    \Ex\left[\left(\bar{Z}_{N}^{O_j}(p_{j,N},q_{j,N})-\sum_{k\ge 0} I_{N,k}(K_k^{O_j})\right)^2\right]=\sum_{k\ge0}\Ex\left[I_{N,k}(P_{N,k}^{O_j}-K_k^{O_j})^2\right] \le \sum_{k\ge0}\sigma_N^{2k}\left|\left|P_{N,k}^{O_j}-K_k^{O_j}\right|\right|_2^2.
\end{align*}
From \eqref{crt}, it follows that right hand side of the above equation goes to zero. Thus, in view of \eqref{las}, we have the desired convergence \eqref{jtc2}. Given joint pointwise convergence, to show joint sheet convergence in \eqref{jtc3} it suffices to show individual sheet convergence. The sheet convergence for full-space is done in \cite{akq} and half-space case can be adapted from \cite{barraquand2023stationary}. The Dirichlet case can be adapted from \cite{par2}, who studied process level convergence for Dirichlet SHE started from Brownian initial data. We omit the details.

\end{proof}

We end this section stating various qualitative properties of $\mathcal{Z}^O(x,s;y,t)$.

\begin{lemma}\label{cont} Fix $O\in \{F,D\}\cup\{H_{\alpha} :\alpha\in \R\}$. 

\begin{itemize}[leftmargin=20pt]
    \item[(a)] Almost surely, $\mathcal{Z}^O(x,s;y,t)$ is continuous in its four parameters.

\item[(b)] For fixed deterministic endpoints and $s<r<t$ almost surely we have the Chapman Kolmogorov identities
\begin{align}\label{ckin}
    \mathcal{Z}^O(x,s;y,t)=\int_{E^O} \mathcal{Z}^O(x,s;z,r)\mathcal{Z}^O(z,r;y,t)dz
\end{align}
where $E^F=\mathbb{R}$ and $E^O=[0,\infty)$ for $O\neq F$. Here $x,y\in \R$ when $O=F$. $x,y\in [0,\infty)$ when $O\neq F$.
    
    \item[(c)] Fix $\alpha\in \R$ and $\alpha_1\le \alpha_2$. We have 
\begin{align}\label{zineq}
    0\le \mathcal{Z}^D \le \mathcal{Z}^F, \quad 0\le \mathcal{Z}^D \le \mathcal{Z}_{\alpha}^H, \quad \mathcal{Z}_{\alpha_2}^H \le \mathcal{Z}_{\alpha_1}^H.
\end{align}
As $\alpha\uparrow \infty$, $\mathcal{Z}_{\alpha}^H \downarrow \mathcal{Z}^D$ pointwise almost surely.
\item[(d)] On a probability $1$ event, simultaneously for all $e\in \mathbb{R}_\uparrow^4$ we have $\mathcal{Z}^F(e)>0$.  For each fixed $x,y>0$ and $s<t$,  we have $\mathcal{Z}^D(x,s;y,t)>0$ almost surely.
\end{itemize}

\end{lemma}

\begin{proof} \textbf{Proof of~(a),(b)}. Continuity of the partition functions and \eqref{ckin} have been established in full and half-space in \cite{alberts2026green} and \cite{gt24} respectively. The proof therein can be adapted in the Dirichlet setting as well. 

\medskip

\noindent\textbf{Proof of~(c)}. At the discrete level, \eqref{zineq} is obvious. Taking the intermediate disorder scaling, in view of Theorem \ref{jtconv}, we have \eqref{zineq}. Note that $\mathbb{E}[\mathcal{Z}_{\alpha}^H(x,s;y,t)]=p_{t-s}^{H_{\alpha}}(x,y) \to p_{t-s}^D(x,y)=\mathbb{E}[\mathcal{Z}^D(x,s;y,t)]$ as $\alpha\uparrow \infty$. Furthermore, $\mathcal{Z}_{\alpha}^H \ge \mathcal{Z}^D\ge 0$. Thus, by the monotone convergence theorem, we have $\mathcal{Z}_\alpha^H \downarrow \mathcal{Z}^D$ pointwise almost surely.

\medskip

\noindent\textbf{Proof of~(d)}. The claim for $\mathcal{Z}^F$ is \cite[Theorem 2.5(i)]{alberts2026green}. To argue pointwise positivity of Dirichlet SHE, we rely on arguments for HSSHE in \cite{gt24}. In \cite[Lemma 2.5]{gt24}, it is shown that $\Ex[\mathcal{Z}_{\alpha}^H(x,s;y,t)^{-1}] \le Cp_{t-s}^{H_{\alpha}}(x,y)^{-1}$ where $C>0$ depends on $t-s$ and $\alpha$. They further show that $C$ can be chosen uniformly in $\alpha$ in any compact set of $\mathbb{R}$. The key estimate that allows them to conclude this is \cite[Eq.~(A.15)]{gt24} which shows $$\sup_{\alpha \le \alpha_0, x,y \geq 0} p_{t-s}^{H_{1/2}}(x,y)/p_{t-s}^{H_{\alpha}}(x,y)\le \til{C}(\alpha_0, t-s).$$
However, using the exact expression for the kernels, if we always restrict ourselves to $x,y\ge a$  for some $a>0$, we can relax the upper bound  on $\alpha$ as we have
$$\sup_{\alpha \ge 1/2, x,y\ge a} p_{t-s}^{H_{1/2}}(x,y)/p_{t-s}^{H_{\alpha}}(x,y)\le \frac{1+e^{-2a^2/(t-s)}}{1-e^{-2a^2/(t-s)}}<\infty.$$
Following the rest of the proof of \cite[Lemma 2.5]{gt24}, we obtain the same negative moment estimate where the $C$ can be now taken free of $\alpha$ for $\alpha\in [1/2,\infty)$ (although it instead depends on $a$ now). Taking $\alpha\to \infty$, by the monotone convergence theorem, we obtain $\Ex[\mathcal{Z}^D(x,s;y,t)^{-1}] \le Cp_{t-s}^D(x,y)^{-1}$. This in particular shows $\mathcal{Z}^D(x,s;y,t)>0$ almost surely. 
\end{proof}

\section{One-point fluctuation estimates} \label{sec:tight}

In this section, we prove two one-point fluctuations results for the half-space KPZ equation.

\subsection{Upper tightness away from the boundary} The main goal of this subsection is to prove one-point upper tightness for the half-space KPZ equation away from the boundary. We shall work with the following assumption throughout this  subsection.

\begin{assumption}\label{a.1} For each $t>0$, let $\mu_t\le 0$ and $x_t>0$. Assume that
\begin{align*}
   x_t \to \infty \mbox{ as }t\to \infty, \qquad |\mu_t/x_t| \le C \mbox{ for all sufficiently large }t,
\end{align*}
    for some constant $C<1$.
\end{assumption}

Our main result in this subsection is the following.

\begin{proposition}\label{p:out} Fix any $\e\in (0,1)$. Adopt Assumption \ref{a.1}. There exists $K(\e)>0$ such that for all large enough $t$ we have
    \begin{align*}
\mathbb{P}\left(\mathcal{H}_{\mu_tt^{-1/3}}^{H}(x_tt^{2/3},t)+\frac{t}{24}+\frac{x_t^2t^{1/3}}{2} \le 2Kt^{1/3}\right) \ge 1-\e.
    \end{align*}
\end{proposition}

When $x_t=\beta t^{1/3}$ and $\mu_t=\alpha t^{1/3}$, with fixed $\beta>0$ and  $\alpha+\beta>0$, this bound and a stronger process convergence result appear in \cite[Proposition 9.7(b) and Theorem 1.7]{ds25}. 

The proof follows the strategy of Section 9 of \cite{ds25}.  The idea is to first establish upper tightness of the infimum and lower tightness of the supremum process on short intervals around $x_t$ and then use the {Brownian Gibbs property of half-space KPZ line ensemble together with}  stochastic monotonicity type arguments to deduce one-point upper tightness.

\begin{lemma}\label{prt} Adopt Assumption \ref{a.1}. Fix $\e\in (0,1)$. For $t\ge 1$, define the process on $z\ge -x_t$ by
\begin{align}\label{defv}
V_t(z) & :=t^{-1/3}\left[\mathcal{H}^{H}_{\mu_t t^{-1/3}}((x_t+z)t^{2/3},t)+\frac{t}{24}\right]+\frac{(x_t+z)^2-z^2}{2}.
\end{align}
Let $r_t=1/\sqrt{x_t}$. For each fixed $z$, we have $M$ depending on $\e$ and $z$ such that for all sufficiently large $t$,
\begin{align*}
    & \mathbb{P}\left(\sup_{y\in [z,z+r_t]} V_t(y)+z^2/2 \ge -M\right) \ge 1-\e, \\ & \mathbb{P}\left(\inf_{y\in [z,z+r_t]} V_t(y)+z^2/2 \le M\right) \ge 1-\e.
\end{align*}
\end{lemma}

Assuming Lemma \ref{prt}, we complete the proof of Proposition \ref{p:out}.

\begin{proof}[Proof of Proposition \ref{p:out}] In terms of the $V_t$ process, our goal is to show that $V_t(0)$ is upper tight.

Towards this end, we first apply Lemma \ref{prt} with $z=1$ and $z=0$ with error $\e/3$ to get $K\ge 2$ such that for all sufficiently large $t$,
\begin{align}\label{ebd}
    \Pr(\mathsf{A}^c) \le \e/3, \quad \Pr(\mathsf{C}) \le \e/3,
\end{align}
where
\begin{align*}
    \mathsf{A}:=\left\{\sup_{y\in[1,1+r_t]} V_t(y) \ge -K\right\}, \quad \mathsf{B}:=\{V_t(0)\ge 2K\}, \quad \mathsf{C}:=\left\{\inf_{y\in[0,r_t]} V_t(y) \ge K\right\}.
\end{align*}
Here the constant $1/2$ in the lemma at $z=1$ has been absorbed into $K$. We assume $t$ is large enough so that $r_t=1/\sqrt{x_t} \le \frac16$. We claim that
\begin{align}\label{e2bd}
    \Pr(\mathsf{C})\ge \tfrac12\Pr(\mathsf{A}\cap\mathsf{B}).
\end{align}
Then 
\begin{align*}
    \Pr(\mathsf{B}) \le \Pr(\mathsf{A}^c)+\Pr(\mathsf{A}\cap \mathsf{B}) \le \Pr(\mathsf{A}^c)+2\Pr(\mathsf{C}) \le \e 
\end{align*}
by \eqref{ebd}, which proves the proposition. 

The proof of \eqref{e2bd} follows from a Brownian Gibbs argument applied to half-space KPZ line ensemble. The proof technique is quite standard but requires a lot of jargon; we only give the key details and refer to \cite{ds25} for definitions. Define $\sigma$ to be the last point of $[1,1+r_t]$ at which $V_t \ge -K$. If there is no such point, we set $\sigma=1$. Note that the interval $[0,\sigma]$ is a stopping domain, in the sense that the event $\{\sigma \ge b\}$ is measurable with respect to~$\sigma\{V_t(y): y\not\in(0,b)\}$. Let $\mathcal{F}_{\mathrm{ext}}$ denote the exterior sigma-algebra of this stopping domain for the top curve of the corresponding half-space line ensemble, including the other curves. Note that $\mathsf{A}, \mathsf{B}$ are $\mathcal{F}_{\mathrm{ext}}$-measurable. Thus by the tower property of conditional expectation we have
\begin{align*}
   \Pr(\mathsf{A}\cap \mathsf{B} \cap \mathsf{C}) = \mathbb{E}\left[\ind_{\mathsf{A}\cap\mathsf{B}}\mathbb{E}\left[\ind_{\mathsf{C}} \mid \mathcal{F}_{\mathrm{ext}}\right]\right].
\end{align*}
On $\mathsf{A}\cap \mathsf{B}$, the endpoint values satisfy $V_t(0)\ge 2K$ and $V_t(\sigma)\ge -K$. We claim that
\begin{align}\label{condfg}
    \ind_{\mathsf{A}\cap\mathsf{B}}\cdot \mathbb{E}\left[\ind_{\mathsf{C}} \mid  \mathcal{F}_{\mathrm{ext}}\right] \ge \ind_{\mathsf{A}\cap\mathsf{B}}\cdot p_t(\sigma), \qquad p_t(\ell):=\Pr\left(\inf_{y\in[0,r_t]} B_{\ell}(y) \ge K\right)
\end{align}
where $B_{\ell}$ is a standard Brownian bridge from $(0,2K)$ to $(\ell,-K)$.  As the deterministic correction in $V_t$ is affine in $z$, the line ensemble corresponding to $V_t$ satisfies the (two-sided) Brownian Gibbs property. As lowering the curves stochastically only decreases the probability of the event $\mathsf{C}$, by stochastic monotonicity we may send the second curve of the line ensemble to $-\infty$ to establish a comparison to Brownian bridge. In this way, \eqref{condfg} follows (see \cite[Lemma 4.13 and 5.4(b)]{ds25}).

Next note that for $y\in [0,r_t]$ and $\ell\in [1,1+r_t]$, $\mathbb{E}(B_{\ell}(y))=2K-3Ky/\ell \ge 2K-3Kr_t \ge 3K/2$. Standard Brownian motion calculation shows
\begin{align*}
    \Pr\left(\inf_{y\in[0,r_t]} B_{\ell}(y) \ge K\right) \ge \Pr\left(\inf_{y\in[0,\ell]} [B_{\ell}(y)-\mathbb{E}(B_\ell(y))] \ge -K/2\right)=1-e^{-K^2/2\ell} \ge 1-e^{-K^2/4} \ge \frac12
\end{align*}
for all $\ell\in [1,1+r_t]$. Inserting this bound  into \eqref{condfg} and taking expectation gives
\begin{align*}
    \Pr(\mathsf{A}\cap \mathsf{B} \cap \mathsf{C}) \ge \tfrac12\Pr(\mathsf{A}\cap\mathsf{B})
\end{align*}
which implies \eqref{e2bd}. This completes the proof.
\end{proof}

We now turn towards the proof of Lemma \ref{prt}. We first prove  point-wise convergence for an integrated version of $V_t$. Define 
\begin{align}\label{defu}
    U_t(z) & =t^{-1/3}\left[\log\left[x_tt^{-1/3}\int_{(x_t+z)t^{2/3}}^{\infty} \mathcal{Z}_{\mu_t t^{-1/3}}^H(y,t)dy\right] +\frac{t}{24}\right]+\frac{(x_t+z)^2-z^2}2.
\end{align}
{The advantage of working with $U_t$ is that we can then make use of  a distributional identity
between this integral
and the value of a full-space SHE evaluated at a point. This  allows us to show pointwise convergence in distribution for $U_t$. We then establish Lemma \ref{prt} by comparing the lower tail of $\sup_{y\in [z,z+r_t]}V_t (y)+z^2/2$  and the upper tail of $\inf_{y\in [z,z+r_t]}V_t (y)+z^2/2$ with the tails of $U_t(z)+z^2/2$.}

\begin{lemma}\label{prt2} Adopt Assumption \ref{a.1}. Suppose the deterministic sequence $z_t$ remains bounded as $t\to \infty$. Then
    \begin{align*}
        U_t(z_t)+\frac{z_t^2}{2} \stackrel{d}{\to} 2^{-1/3}\operatorname{TW}_{\operatorname{GUE}}
    \end{align*}
    where $\operatorname{TW}_{\operatorname{GUE}}$ is a GUE Tracy-Widom random variable.
\end{lemma}

\begin{proof} Let $B(\cdot)$ be a standard Brownian motion independent of the noise. For each $\alpha\in \mathbb{R}$, define 
\begin{align*}
    \mathcal{Z}_{\alpha}^{F,B}(x,t):=\int_0^\infty e^{B(y)-\alpha y}\mathcal{Z}^F(y,0;x,t)dy.
\end{align*}
$\mathcal{Z}_{\alpha}^{F,B}$ is the full space SHE with initial data $\ind_{y\ge 0}e^{B(y)-\alpha y}$. In \cite{ds25}, a one-point distributional identity between such SHE with half-space SHE was identified. In particular using \cite[Proposition 1.3]{ds25} we have
\begin{align*}
    \int_{(x_t+z_t)t^{2/3}}^{\infty} \mathcal{Z}_{\mu_tt^{-1/3}}^H(y,t)dy & \stackrel{d}{=} 2 \mathcal{Z}_{\mu_tt^{-1/3}}^{F,B}(-(x_t+z_t)t^{2/3},t)   \stackrel{d}{=} 2e^{-(x_t+z_t)^2t^{1/3}/2}\cdot \mathcal{Z}_{(\mu_t+x_t+z_t)t^{-1/3}}^{F,B}(0,t).
\end{align*}
The second equality in distribution above is due to shear identity (see \cite[Remark 1.14]{bcf}). 
For simplicity set $\alpha=\alpha(t):=(\mu_t+x_t+z_t)t^{-1/3}$. The preceding distributional equality gives
\begin{align*}
    U_t(z_t)+\frac{z_t^2}{2} & \stackrel{d}{=} t^{-1/3}\left[\log\left[2x_tt^{-1/3} \mathcal{Z}_{\alpha}^{F,B}(0,t)\right] +\frac{t}{24}\right] \\ & = t^{-1/3}\left[\log \mathcal{Z}^{F}(0,t) +\frac{t}{24}\right] +t^{-1/3}\log\frac{\alpha \mathcal{Z}_{\alpha}^{F,B}(0,t)}{\mathcal{Z}^{F}(0,t)}-t^{-1/3}\log \left(\frac{\mu_t}{2x_t}+\frac12+\frac{z_t}{2x_t}\right). 
\end{align*}
By the assumptions of the lemma, $z_t/x_t \to 0$ and $\mu_t/x_t+1$ lies in $[1-C,1]$ for large $t$. Thus $t^{-1/3}\log \left(\frac{\mu_t}{2x_t}+\frac12+\frac{z_t}{2x_t}\right)\to 0$. Also $\alpha t^{1/3} \ge (1-C)x_t+z_t \to \infty$ so $\alpha>0$ eventually. We claim that 
 \begin{align}\label{claim1}
       t^{-1/3}\log \frac{\alpha \mathcal{Z}_{\alpha}^{F,B}(0,t)}{\mathcal{Z}^F(0,t)} \stackrel{p}{\to} 0.
    \end{align}
Assuming the above claim, the lemma now follows as $t^{-1/3}\left[\log \mathcal{Z}^{F}(0,t) +\frac{t}{24}\right] \stackrel{d}{\to} 2^{-1/3}\operatorname{TW}_{\operatorname{GUE}}$ by one-point distributional convergence of full-space KPZ equation \cite{acq}. We are thus left to show \eqref{claim1}.
   
    Towards this end, following the definition of $\mathcal{Z}_{\alpha}^{F,B}$ we write
     \begin{align}\label{zdec}
       \frac{\alpha \mathcal{Z}_{\alpha}^{F,B}(0,t)}{\mathcal{Z}^F(0,0;0,t)} = \alpha\int_0^{\infty} e^{B(y)-\alpha y+\mathcal{H}^F(y,0;0,t)-\mathcal{H}^F(0,0;0,t)}dy.
    \end{align}
We divide the above integral into two ranges: $[0,\sqrt{t/\alpha}]$ and $[\sqrt{t/\alpha},\infty)$ and write right hand side of ${\eqref{zdec}} \stackrel{d}{=}\mathbf{I}+\mathbf{II}$ where
\begin{align*}
\mathbf{I}:=\alpha\int_0^{\sqrt{t/\alpha}} e^{A_t(y)-\alpha y}dy, \quad \mathbf{II}:= \alpha\int_{\sqrt{t/\alpha}}^{\infty} e^{A_t(y)-\alpha y}dy
\end{align*}
and where $A_t(y):=B(y)+\mathcal{H}^F(y,t)-\mathcal{H}^F(0,t)$. We shall show 
\begin{align}\label{claim2}
   t^{-1/3}\log (\mathbf{I}) \stackrel{p}{\to} 0 \mbox{ and } t^{-1/3}\log (\mathbf{II}) \stackrel{p}{\to} -\infty 
\end{align}
which implies $t^{-1/3}\log (\mathbf{I}+\mathbf{II}) \stackrel{p}{\to} 0$ and proves \eqref{claim1}. To prove \eqref{claim2}, note that
\begin{align*}
    \mathbf{I} & \le \left[\sup_{0\le y\le \sqrt{t/\alpha}}e^{ A_t(y)}\right]\int_0^{\sqrt{t/\alpha}} \alpha e^{-\alpha y}dy = \left[\sup_{0\le y\le \sqrt{t/\alpha}}e^{ A_t(y)}\right](1-e^{-\sqrt{\alpha t}}), \\
    \mathbf{I} & \ge \left[\inf_{0\le y\le \sqrt{t/\alpha}}e^{ A_t(y)}\right]\int_0^{\sqrt{t/\alpha}} \alpha e^{-\alpha y}dy = \left[\inf_{0\le y\le \sqrt{t/\alpha}}e^{ A_t(y)}\right](1-e^{-\sqrt{\alpha t}}).
\end{align*}
Thus
\begin{align*}
   t^{-1/3}|\log (\mathbf{I})| & \le -t^{-1/3}\log (1-e^{-\sqrt{\alpha t}}) + t^{-1/3} \sup_{0\le y\le \sqrt{t/\alpha}} |A_t(y)| \\ & \le -t^{-1/3}\log (1-e^{-\sqrt{\alpha t}})+ \sup_{0\le u \le  (\alpha t^{1/3})^{-1/2}} |t^{-1/3}B(ut^{2/3})| \ + \\ & \hspace{4cm}+\sup_{0\le u \le  (\alpha t^{1/3})^{-1/2}}t^{-1/3}|\mathcal{H}^F(ut^{2/3},t)-\mathcal{H}^F(0,t)|.
\end{align*}
The deterministic logarithmic term above goes to zero since $\alpha t\to \infty$. By Brownian scaling, the supremum of $ |t^{-1/3}B(ut^{2/3})|$ on $[0,(\alpha t^{1/3})^{-1/2}]$ goes to zero as $\alpha t^{1/3} \to \infty$. By \cite[Theorem 1.3]{cgh}, the supremum of $t^{-1/3}|\mathcal{H}^F(ut^{2/3},t)-\mathcal{H}^F(0,t)|$ on $[0,(\alpha t^{1/3})^{-1/2}]$ goes to zero in probability. Thus all in all this verifies the first part of \eqref{claim2}. For the second part
\begin{align*}
    \mathbf{II} & \le \left[\sup_{y\ge \sqrt{t/\alpha}} e^{A_t(y)-\alpha y/2}\right]\cdot \int_{\sqrt{t/\alpha}}^{\infty} \alpha e^{-\alpha y/2}dy = 2e^{-\sqrt{\alpha t}/2} \cdot \left[\sup_{y\ge \sqrt{t/\alpha}} e^{A_t(y)-\alpha y/2}\right]
\end{align*}
which implies
\begin{align*}
   t^{-1/3} \log (\mathbf{II}) & \le -\sqrt{\alpha t^{1/3}}/2+ t^{-1/3}\log 2 \\ & \hspace{1cm}+ t^{-1/3}\left[\sup_{y\ge 0} {(B(y)-\alpha y/2)}\right]+t^{-1/3}\sup_{y \ge 0}\mathcal{H}^F(y,t)-t^{-1/3}\mathcal{H}^F(0,t).
\end{align*}
It is well known \cite[Exercise 3.5.9]{ks97} that $t^{-1/3}\left[\sup_{y\ge 0} {(B(y)-\alpha y/2)}\right]$ is distributed as an Exponential random variable with mean $1/(\alpha t^{1/3})$. By \cite[Proposition 4.2]{cgh} $t^{-1/3}[\sup_{y \ge 0}\mathcal{H}^F(y,t)+t/24]$ is upper tight in $t$ and by \cite{acq} that $t^{-1/3}[\mathcal{H}^F(0,t)+t/24]$ converges to $2^{-1/3}\operatorname{TW}_{\operatorname{GUE}}$. As $\alpha t^{1/3}\to \infty$, we thus get that the second line is tight in $t$ and the first line goes to $-\infty$. This verifies the second assertion in \eqref{claim2}, completing the proof. 
\end{proof}

\begin{proof}[Proof of Lemma \ref{prt}]
By the definitions of $U_t$ and $V_t$ from \eqref{defu} and \eqref{defv}
\begin{align*}
    e^{t^{1/3}U_t(z)}  = x_tt^{1/3}\int_{z}^{\infty} e^{t^{1/3}V_t(y)-x_tt^{1/3}(y-z)}dy  & \ge  x_tt^{1/3}\int_{z}^{z+r_t} e^{t^{1/3}V_t(y)-x_tt^{1/3}(y-z)}dy \\ & \ge   \left[\inf_{y\in [z,z+r_t]} e^{t^{1/3}V_t(y)}\right] \cdot \int_{z}^{z+r_t} x_tt^{1/3} e^{-x_tt^{1/3}(y-z)}dy. 
\end{align*}
The last integral evaluates to $(1-e^{-x_tt^{1/3}r_t})$. Inserting this above and taking logarithms and rearranging terms we get
\begin{align*}
    \inf_{y\in [z,z+r_t]} {V_t(y)} +z^2/2 \le U_t(z)+z^2/2 -t^{-1/3}\log(1-e^{-x_tt^{1/3}r_t}).
\end{align*}
As $r_t=1/\sqrt{x_t}$ and $x_t\to \infty$, we have $t^{-1/3}\log(1-e^{-x_tt^{1/3}r_t}) \to 0$. Owing to the pointwise convergence of $U_t(z)+z^2/2$ from Lemma \ref{prt2}, we thus have upper tightness of $\inf_{y\in [z,z+r_t]} {V_t(y)} +z^2/2$.

On the other hand, the definition of $U_t$ from \eqref{defu} gives the exact identity
\begin{align*}
   t^{-1/3}\log \frac{\int\limits_{(x_t+z+r_t)t^{2/3}}^\infty \mathcal{Z}_{\mu_t t^{-1/3}}^H(y,t)dy}{\int\limits_{(x_t+z)t^{2/3}}^\infty \mathcal{Z}_{\mu_t t^{-1/3}}^H(y,t)dy} & = U_t(z+r_t)-U_t(z)-x_tr_t.
\end{align*}
Applying Lemma \ref{prt2} at $z$ and $z+r_t$, we see that $U_t(z+r_t)-U_t(z)$ is tight while $x_tr_t=\sqrt{x_t}\to \infty$. Thus the integral in the numerator $\int\limits_{(x_t+z+r_t)t^{2/3}}^\infty \mathcal{Z}_{\mu_t t^{-1/3}}^H(y,t)dy$ is at most half the integral in the denominator  $\int\limits_{(x_t+z)t^{2/3}}^\infty \mathcal{Z}_{\mu_t t^{-1/3}}^H(y,t)dy$ with probability tending to $1$. On this event, we have
\begin{align*}
    \int_{(x_t+z)t^{2/3}}^\infty \mathcal{Z}_{\mu_t t^{-1/3}}^H(y,t)dy & \le 2\int_{(x_t+z)t^{2/3}}^{(x_t+z+r_t)t^{2/3}} \mathcal{Z}_{\mu_t t^{-1/3}}^H(y,t)dy \\ & = 2t^{2/3}\int_{z}^{z+r_t} \mathcal{Z}_{\mu_t t^{-1/3}}^H((x_t+y)t^{2/3},t)dy \\ & = 2t^{2/3}\int_{z}^{z+r_t} e^{t^{1/3}V_t(y)-t^{1/3}(x_t^2+2yx_t)/2-t/24} dy
\end{align*}
where in the last line we use the definition of $V_t$ from \eqref{defv}.
Consequently on the same event,
\begin{align*}
    e^{t^{1/3}U_t(z)} \le  2x_tt^{1/3}\int_{z}^{z+r_t} e^{t^{1/3}V_t(y)-x_tt^{1/3}(y-z)} dy \le \left[\sup_{y\in [z,z+r_t]} e^{t^{1/3}V_t(y)}\right] \cdot 2(1-e^{-x_tt^{1/3}r_t}). 
\end{align*}
Taking logarithms again gives
\begin{align*}
    \sup_{y\in [z,z+r_t]} {V_t(y)} +z^2/2\ge U_t(z)+z^2/2 -t^{-1/3}\log[2(1-e^{-x_tt^{1/3}r_t})]
\end{align*}
on an event whose probability is tending to $1$.
Since $x_tt^{1/3}r_t=t^{1/3}\sqrt{x_t}\to \infty$, $-t^{-1/3}\log[2(1-e^{-x_tt^{1/3}r_t})]$ goes to zero. By Lemma \ref{prt2}, $U_t(z)+z^2/2$ is lower tight. Thus $\sup_{y\in [z,z+r_t]} {V_t(y)} +z^2/2$ is lower tight. 
\end{proof}

\subsection{Gaussian fluctuations in bound phase} In this subsection, we prove Gaussian fluctuations for the half-space KPZ equation away from the boundary when the boundary strength is sufficiently strong. 

\begin{proposition}\label{gauss} For each $t>0$, let $x=x(t)>0$ and $b=b(t)>0$. Suppose that as $t\to \infty$, $x\to \infty$ and $bt^{1/3}\to \infty$ with $x\le (1-\eta)bt$ for all large $t$ and for some $\eta\in (0,1)$. Then
    \begin{align*}
        \frac{\mathcal{H}_{-b}^H(x,t)+\frac{t}{24}-\frac{b^2t}{2}+bx}{\sqrt{bt-x}} \stackrel{d}{\to} N(0,1).
    \end{align*}
\end{proposition}

\begin{proof} We divide the proof into three steps.

\medskip

\noindent\textbf{Step 1.} In this step we prove the convergence for integrated versions $\mathcal{Z}_{-b}^H$:
\begin{align}
    \label{cla1}
    \frac{\log \int\limits_{x}^{\infty}\mathcal{Z}_{-b}^H(y,t)dy+\frac{t}{24}-\frac{b^2t}{2}+bx}{\sqrt{bt-x}} \stackrel{d}{\to} N(0,1).
\end{align}
To prove \eqref{cla1} we again use the distributional equality in \cite{ds25}. Take $B$ to be a two-sided standard Brownian motion independent of $\xi$. By Proposition 1.3 in \cite{ds25} we have
\begin{align}\label{dis1}
    \int_{x}^{\infty}\mathcal{Z}_{-b}^H(y,t)dy \stackrel{d}{=} 2 \int_0^{\infty} e^{B(z)+bz}\mathcal{Z}^F(z,0;-x,t)dz.
\end{align}
Write $a=bt-x$. Observe that
\begin{equation}
    \label{dis2}
    \begin{aligned}
    \int_0^{\infty} e^{B(z)+bz}\mathcal{Z}^F(z,0;-x,t)dz & = \int_{-a}^{\infty} e^{B(a+u)+b(a+u)}\mathcal{Z}^F(a+u,0;-x,t)du \\ & = e^{b^2t/2-bx}\int_{-a}^{\infty} e^{B(a+u)}e^{bu+b^2t/2}\mathcal{Z}^F(a+u,0;-x,t)du \\ &  \stackrel{d}{=} e^{b^2t/2-bx+B(a)}\int_{-a}^{\infty} e^{B(a+u)-B(a)}\mathcal{Z}^F(u,0;0,t)du
\end{aligned}
\end{equation}
where in the last line we use the translation and shear invariance for full space SHE:
\begin{align*}
    \left(\log\mathcal{Z}^F(a+u,0;-x,t)+\frac{(a+u+x)^2}{2t}\right)_{u\in \mathbb{R}} \stackrel{d}{=}\left(\log\mathcal{Z}^F(u,0;0,t)+\frac{u^2}{2t}\right)_{u\in \mathbb{R}}.
\end{align*}
For a Borel set $E\subset \mathbb{R}$ we define
\begin{align*}
    I(E) & := \int_{E} e^{B(a+u)-B(a)}\mathcal{Z}^F(u,0;0,t)du.
\end{align*}
Let $I_{-}=I((-\infty,0])$ and $I_{+}=I([0,\infty))$. Observe that $I_+ \le I([-a,\infty)) \le I_++I_-$. $\log I_+, \log I_-$ are KPZ equation with half-Brownian initial data. We know from \cite[Corollary 8]{cq13}, that $$\log I_\pm+\frac{t}{24} =O_p(t^{1/3}).$$ 
Thus $\log I([-a,\infty))+\frac{t}{24} =O_p(t^{1/3})$. In view of the distributional equalities \eqref{dis1} and \eqref{dis2}
\begin{align*}
    \log \int_{x}^{\infty}\mathcal{Z}_{-b}^H(y,t)dy + \frac{t}{24} \stackrel{d}{=} b^2t/2-bx+B(a)+O_p(t^{1/3}).
\end{align*}
Dividing by $\sqrt{a}$ both sides leads to \eqref{cla1}.

\medskip

\noindent\textbf{Step 2.} In this step we compare $\mathcal{Z}_{-b}^H(x,t)$ with its integrated versions. Let $W$ be a Brownian motion independent of the noise. Let $\mathcal{P}_{-b}(y,t):=\int_0^{\infty}e^{W(w)-bw}\mathcal{Z}_{-b}^H(w,0;y,t)dw$.

For each $\ell\in (0,x)$, we claim that with probability $1$ we have the following two inequalities

\begin{align}\label{pc1}
    & \mathcal{Z}_{-b}^H(x,t) \int_{x}^{\infty}\frac{\mathcal{P}_{-b}(y,t)}{\mathcal{P}_{-b}(x,t)}dy \ge \int_{x}^{\infty}\mathcal{Z}_{-b}^H(y,t)dy.
\end{align}

\begin{align}\label{pc2}
    & \mathcal{Z}_{-b}^H(x,t) \int_{x-\ell}^{x}\frac{\mathcal{P}_{-b}(z,t)}{\mathcal{P}_{-b}(x,t)}dz  \le \int_{x-\ell}^\infty \mathcal{Z}_{-b}^H(z,t)dz.
\end{align}

To prove \eqref{pc1}-\eqref{pc2}, we recall a path crossing inequality from \cite{gt24}. For $y,w\ge 0$ with $x\le y$ by \cite[Lemma 5.1]{gt24} we have
\begin{align*}
    \mathcal{Z}_{-b}^H(0,0;x,t)\mathcal{Z}_{-b}^H(w,0;y,t) \ge \mathcal{Z}_{-b}^H(w,0;x,t)\mathcal{Z}_{-b}^H(0,0;y,t).
\end{align*}
 Integrating both sides of the above equation with respect to~$e^{W(w)-bw}dw$ over $[0,\infty)$ gives us
\begin{align*}
    & \mathcal{Z}_{-b}^H(x,t)\mathcal{P}_{-b}(y,t) \ge \mathcal{Z}_{-b}^H(y,t)\mathcal{P}_{-b}(x,t).
\end{align*}
 Dividing $\mathcal{P}_{-b}(x,t)$ both sides of the above equation and integrating with respect to~$dy$ over $[x,\infty)$, gives \eqref{pc1}.  Analogously taking $0\le z \le x$ we get the reverse inequality
\begin{align*}
    & \mathcal{Z}_{-b}^H(x,t)\mathcal{P}_{-b}(z,t) \le \mathcal{Z}_{-b}^H(z,t)\mathcal{P}_{-b}(x,t).
\end{align*}
 Dividing $\mathcal{P}_{-b}(x,t)$ both sides of the above equation and integrating with respect to~$dz$ over $[x-\ell,x]$, gives 
\begin{align*}
    & \mathcal{Z}_{-b}^H(x,t) \int_{x-\ell}^{x}\frac{\mathcal{P}_{-b}(z,t)}{\mathcal{P}_{-b}(x,t)}dz  \le \int_{x-\ell}^x \mathcal{Z}_{-b}^H(z,t)dz
\end{align*}
which implies \eqref{pc2}. This completes our work for this step.

\medskip

\noindent \textbf{Step 3.} Let $\ell=1/(b+1)$. As $x\to \infty$, we have $0<\ell<x$ for large enough $t$. In this step we claim that
\begin{align}\label{cla2}
    \frac{1}{\sqrt{bt-x}}\log \int_{x}^{\infty}\frac{\mathcal{P}_{-b}(y,t)}{\mathcal{P}_{-b}(x,t)}dy \stackrel{p}{\to} 0, \quad \frac{1}{\sqrt{bt-x}}\log \int_{x-\ell}^{x}\frac{\mathcal{P}_{-b}(y,t)}{\mathcal{P}_{-b}(x,t)}dy \stackrel{p}{\to} 0.
\end{align}
Note that \eqref{cla1} holds with $x$ replaced by $x-\ell$ as $b\ell \le 1$ and $\sqrt{bt-x}/\sqrt{bt-x+\ell}\to 1$. In view of the inequalities in \eqref{pc1}-\eqref{pc2}, and the convergence in \eqref{cla1}, the above claim leads to the desired convergence for $\mathcal{H}_{-b}^H(x,t)$. We are thus left to show \eqref{cla2}.

Towards this end, we recall from \cite{barraquand2023stationary} that $W(x)-bx$ is stationary initial data for $\mathcal{H}_{-b}^H(\cdot,\cdot)$. Thus
\begin{align}\label{eqd}
 \int_{x}^{\infty}\frac{\mathcal{P}_{-b}(y,t)}{\mathcal{P}_{-b}(x,t)}dy \stackrel{d}{=} \int_0^{\infty} e^{W(y)-by}dy, \quad \int_{x-\ell}^{x}\frac{\mathcal{P}_{-b}(y,t)}{\mathcal{P}_{-b}(x,t)}dy  \stackrel{d}{=} \int_0^{\ell} e^{W(y)+by}dy.
\end{align}
We have
\begin{align}\label{pc11}
    \ell \exp\left(-\sup_{0\le x\le 1}|W(x)|-1\right) & \le \int_0^{\infty} e^{W(x)-bx}dx \le \frac{2}{b}\exp\left(\sup_{x\ge 0} (W(x)-bx/2)\right), \\ \label{pc22}
    \ell \exp\left(-\sup_{0\le x\le 1}|W(x)|\right) & \le \int_0^{\ell} e^{W(x)+bx}dx \le \ell \exp\left(\sup_{0\le x\le 1}|W(x)|+1\right).
\end{align}
Note that $\sup_{0\le x\le 1}|W(x)|=O_p(1)$. By \cite[Exercise 3.5.9]{ks97} $\sup_{x\ge 0} (W(x)-bx/2)$ is distributed as an exponential random variable with mean $1/b$. Thus, $\sup_{x\ge 0} (W(x)-bx/2)=O_p(1/b)$. By our assumptions on $b,t,x$, $\log\ell/\sqrt{bt-x} \to 0$, $\log(2/b)/\sqrt{bt-x} \to 0$, and $1/(b\sqrt{bt-x}) \to 0$. Thus, upon taking logarithms and dividing by $\sqrt{bt-x}$, all the upper and lower bounds in \eqref{pc11} and \eqref{pc22} go to zero in probability. In view of \eqref{eqd}, this verifies \eqref{cla2}. 
\end{proof}

\section{Uniform comparison via path crossing inequalities} \label{sec:pathcr}

The goal of this section is to establish various comparisons among SHEs defined in Section \ref{sec:jtconv}. These comparisons essentially come from the partition function of the polymer description of SHE. Our first result concerns monotonicity of the quenched probability of polymers touching the diagonal with respect to~the starting and ending points.

\begin{lemma}\label{lem:cross} Suppose $O\in \{F\}\cup \{H_{\alpha} : \alpha\in \R\}$.  With probability $1$ we have 
\begin{equation}
    \label{crosseq}
    \begin{aligned}
   &\mathcal{Z}^O(a_2,s;b_2,t)\left(\mathcal{Z}^O(a_1,s;b_1,t)-\mathcal{Z}^D(a_1,s;b_1,t)\right) \\ & \hspace{3cm} \le   \mathcal{Z}^O(a_1,s;b_1,t)\left(\mathcal{Z}^O(a_2,s;b_2,t)-\mathcal{Z}^D(a_2,s;b_2,t)\right)
\end{aligned}
\end{equation}
simultaneously for all $s<t$, $0<a_2 \le a_1$, and $0<b_2\le b_1$. 
\end{lemma}
Note that the ratio $\frac{\mathcal{Z}^O(x,s;y,t)-\mathcal{Z}^D(x,s;y,t)}{\mathcal{Z}^O(x,s;y,t)}$ can be viewed as the quenched probability of polymer touching the boundary. Intuitively, this quenched probability should decrease as $x,y$ move further away from the boundary. The above lemma establishes this intuition.

\begin{proof} We first prove the lemma at the discrete level. Suppose $i_1,i_2,j,m_1,m_2,n$ are integers satisfying $i_1\le i_2$, $i_1 \ge j$, $m_1\le m_2$, $m_1 \ge n$ and $j<n$. Let $\mbf x = (i_1,j),\mbf y = (i_2,j),\mbf z = (m_1,n)$, and $\mbf w = (m_2,n)$. We recall the various discrete partition functions and corresponding notations defined in the beginning of Section \ref{sec:jtconv}. Let $Z^T=Z^O-Z^D$. We claim that
\begin{align}\label{cross1}
    Z^D(\mbf x,\mbf z) Z^T(\mbf y,\mbf w) \le Z^T(\mbf x,\mbf z)Z^D(\mbf y,\mbf w).
\end{align}
\begin{figure}[h!]
    \centering
    \includegraphics[width=1\linewidth]{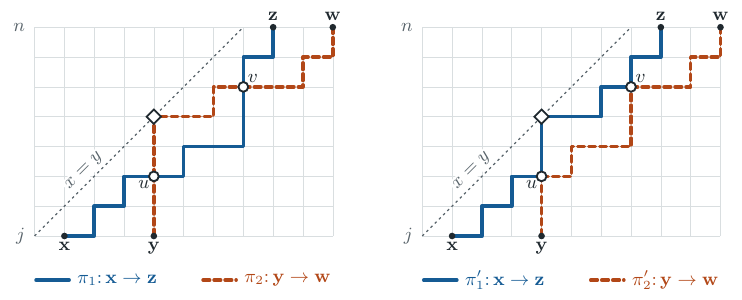}
    \caption{\textbf{Left}: $\pi_1$ is a diagonal-avoiding path from $\mbf x$ to $\mbf z$ and $\pi_2$ is a diagonal touching path from $\mbf{y}$ to $\mbf{w}$. The above illustration is when $O=H$. When $O=F$, $\pi_2$ may cross the diagonal. \textbf{Right}: After the exchange operation, the resulting paths $\pi_1'$ and $\pi_2'$ are shown on the right.}
    \label{fig:placeholder}
\end{figure}

The proof of \eqref{cross1} is a path crossing type argument which is quite a standard geometric argument applied in polymer contexts (see \cite{seppalainen2012scaling,georgiou2015ratios,alberts2026green,gt24}). We refer to Figure \ref{fig:placeholder} for an illustration of the proof. 

We call an upright path $\pi: \mathbf{u}_1\to \mathbf{u}_2$ a $T$-path if it touches the diagonal. We write $\pi:\mathbf{u}_1\stackrel{T}{\to} \mathbf{u}_2$ in that case. We call an upright path $\pi: \mathbf{u}_1\to \mathbf{u}_2$ a $D$-path if it avoids the diagonal. We write $\pi:\mathbf{u}_1\stackrel{D}{\to} \mathbf{u}_2$ in that case. Suppose $\pi_1$ is any $D$-path from $\mbf x$ to $\mbf z$ and $\pi_2$ is a $T$-path from $\mbf y$ to $\mbf w$. Then $\pi_1$ and $\pi_2$ must intersect. Due to planarity, the paths must meet before the first diagonal visit of $\pi_2$ and after the last diagonal visit of $\pi_2$. Let $u$ and $v$ be the first and last common vertices between $\pi_1$ and $\pi_2$. Exchanging the portion of paths between $u$ and $v$, gives us a $T$-path $\pi_1'$  from $\mbf x$ to $\mbf z$ and a $D$-path $\pi_2'$ from $\mbf y$ to $\mbf w$. This exchange map is injective, since the first and last common vertices are preserved. But it need not be surjective. Hence, if $W(\pi)$ denotes the weight of a path $\pi$, since the weights are all nonnegative, we have 
    \begin{align*}
     Z^D(\mbf x,\mbf z) Z^T(\mbf y,\mbf w) = \sum_{\pi_1:\mbf x \stackrel{D}{\to} \mbf z} \sum_{\pi_2:\mbf y \stackrel{T}{\to} \mbf w} W(\pi_1)W(\pi_2) \le  \sum_{\pi_1':\mbf x \stackrel{T}{\to} \mbf z} \sum_{\pi_2':\mbf y \stackrel{D}{\to} \mbf w} W(\pi_1')W(\pi_2') = Z^T(\mbf x,\mbf z)Z^D(\mbf y,\mbf w).  
    \end{align*}
Adding $Z^T(\mbf x,\mbf z) Z^T(\mbf y,\mbf w)$ to both sides of \eqref{cross1} and using $Z^O=Z^D+Z^T$ relation leads to
\begin{align*}
    Z^O(\mbf x,\mbf z) Z^T(\mbf y,\mbf w) \le Z^T(\mbf x,\mbf z)Z^O(\mbf y,\mbf w)
\end{align*}
for $O\in \{F,H\}$. Taking the intermediate disorder scaling of the above inequality, in view of Theorem \ref{jtconv} leads to a probability $1$ event where
\eqref{crosseq} holds for fixed $s<t$, $0<a_2\le a_1$, and $0<b_2\le b_1$. The common probability $1$ event is then obtained by taking the intersection of the probability one events  over rational time and space points and extending it via continuity from Lemma \ref{cont}(a).
\end{proof}

We use the above lemma to give a pathwise ordering of certain ratios of partition functions in the following proposition. This will allow us to control partition functions uniformly. 

Fix $u=(x,s;y,t)\in \mathbb{R}_{\uparrow}^4$. Conditioned on the  noise $\xi$, let $\Pr_{u}^{F,\xi}$ be a measure on $C([s,t])$ whose finite-dimensional distribution is given by
	\begin{align*}
		\Pr_u^{F,\xi}(X({t_1})\in dx_1, \ldots, X({t_k})\in dx_k)=\frac1{\calZ^F(u)}\prod_{j=0}^k \calZ^F(x_j,t_j;x_{j+1},t_{j+1})dx_1\cdots dx_k
	\end{align*}
	for $s=t_0< t_1<\cdots<t_k< t_{k+1}=t$, with $x_0=x$ and $x_{k+1}=y$. $\mathbb{P}_u^{F,\xi}$ is the full-space continuum directed polymer measure studied extensively in \cite{akq2,alberts2026green}.

\begin{proposition}\label{unic} Fix $T_1<T_2$ and $0<r<c$. Fix $O\in \{F\}\cup\{H_{\alpha} :\alpha\in \R\}$ and set $u=(r,T_1;r,T_2)$ and 
\begin{align}\label{quen}
    p^{\xi}_u:=\mathbb{P}_{u}^{F,\xi}(0<X(t)<c \mbox{ for all }t\in [T_1,T_2]).
\end{align}
 Consider the set $\mathcal{R}_c=\{e=(a,s;b,t) : T_1<s<t<T_2, a,b \ge c\}$. There exists a probability $1$ event on which simultaneously for all $e\in \mathcal{R}_c$ we have
\begin{align}\label{equnic}
    \mathcal{Z}^D(e)\left(\mathcal{Z}^O(u)-\mathcal{Z}^D(u)\right)\ge p^{\xi}_u\cdot \mathcal{Z}^F(u)\left(\mathcal{Z}^O(e)-\mathcal{Z}^D(e)\right).
\end{align}
\end{proposition}

To prove Proposition \ref{unic}, we require one identification of Dirichlet partition functions in terms of polymer measures.
The following is a point-to-point counterpart of \cite[Lemma 3.4]{dunlapsorensen24}.

\begin{lemma}\label{lempre} Let $u=(x,s;y,t)\in \mathbb{R}_\uparrow^4$ with $x,y>0$. Almost surely, we have
    \begin{align}\label{preq}
        \calZ^D(u)=\calZ^F(u)\cdot \Pr_{u}^{F,\xi}\left(\min_{s\le v\le t} X(v)>0\right).
    \end{align}
\end{lemma}
\begin{proof} Fix $s=t_0<t_1<\cdots<t_k<t_{k+1}=t$ and set $x=x_0$ and $y=x_{k+1}$. By Chapman Kolmogorov identity in Lemma \ref{cont}(b) we have
\begin{align*}
    \calZ^D(u) & =\int_{[0,\infty)^{k}} \prod_{i=0}^k \calZ^D(x_i,t_i;x_{i+1},t_{i+1})\prod_{i=1}^k dx_i \\ & \le \int_{[0,\infty)^{k}} \prod_{i=0}^k \calZ^F(x_i,t_i;x_{i+1},t_{i+1})\prod_{i=1}^k dx_i = \calZ^F(u)\cdot \mathbb{P}_u^{F,\xi}\left(\min_{i=1}^k X(t_i)\geq 0\right).
\end{align*}
We take dyadic mesh of times. Using continuity of paths, we may take limit of the above display as mesh size go to zero to get
\begin{align}\label{ty1}
    \calZ^D(u) \le \calZ^F(u)\cdot \mathbb{P}_u^{F,\xi}\left(\min_{s\le v\le t} X(v)\ge 0\right)
\end{align}
almost surely. It follows from the properties of full-space SHE that 
\begin{align}
\label{ty2}
    \Ex\left[\calZ^F(u)\cdot \mathbb{P}_u^{F,\xi}\left(X(\cdot) \in A\right)\right]=p_{t-s}^F(x,y)\cdot \Pr_B\left(B^{br}(\cdot) \in A\right)
\end{align}
where $B^{br}$ is a Brownian bridge on $[s,t]$ from $x$ to $y$ under $\Pr_B$ and the law is independent of  $\xi$. By exact Brownian motion calculations $$p_{t-s}^F(x,y)\cdot \Pr_B\left(\min_{s\le v\le t} B^{br}(v)\ge 0\right)=p_{t-s}^D(x,y)=\Ex[\calZ^D(u)].$$ 
Thus, in view of \eqref{ty1} and \eqref{ty2}, almost surely we have
\begin{align*}
    \calZ^D(u) = \calZ^F(u)\cdot \mathbb{P}_u^{F,\xi}\left(\min_{s\le v\le t} X(v)\ge 0\right).
\end{align*}
\eqref{ty2} also implies $\mathbb{P}_u^{F,\xi}\left(\min_{s\le v\le t} X(v)= 0\right)=0$ almost surely. This forces \eqref{preq} completing the proof.
\end{proof}

\begin{proof}[Proof of Proposition \ref{unic}] The proof follows by considering polymer paths from $(r,T_1)$ to $(r,T_2)$ restricted to $(0,c)$ and comparing the middle portion from $(z,s)$ to $(w,t)$ to polymer paths from $(a,s)$ to $(b,t)$ via Lemma \ref{lem:cross}. See Figure \ref{fig2} for an illustration.

\begin{figure}[h!]
    \centering
    \includegraphics[width=0.5\linewidth]{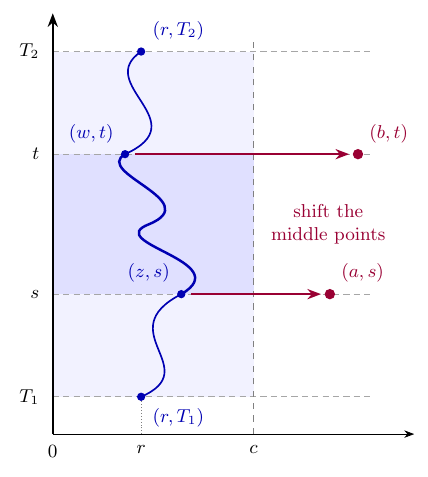}
    \caption{Comparison used in the proof of Proposition \ref{unic}}
    \label{fig2}
\end{figure}

\noindent By Chapman-Kolmogorov equations for SHE we have
    \begin{align*}
        \mathcal{Z}^O(r,T_1;r,T_2) & \ge \int_0^\infty\int_0^{\infty} \mathcal{Z}^O(r,T_1;z,s)\mathcal{Z}^O(z,s;w,t)\mathcal{Z}^O(w,t;r,T_2)dzdw.
    \end{align*}
    The above is an equality when $O=H\in \{H_\alpha:\alpha \in \mathbb R\}$. Since $\mathcal{Z}^O(\cdot) \ge \mathcal{Z}^D(\cdot)$, we get that
      \begin{align}\label{c0}
        \mathcal{Z}^O(r,T_1;r,T_2) &  \ge \int_0^\infty\int_0^{\infty} \mathcal{Z}^D(r,T_1;z,s)\mathcal{Z}^O(z,s;w,t)\mathcal{Z}^D(w,t;r,T_2)dzdw.
    \end{align}
    On the other hand, by Chapman-Kolmogorov equations we also have
    \begin{align}\label{c1}
        \mathcal{Z}^D(r,T_1;r,T_2)=\int_0^\infty\int_0^{\infty} \mathcal{Z}^D(r,T_1;z,s)\mathcal{Z}^D(z,s;w,t)\mathcal{Z}^D(w,t;r,T_2)dzdw.
    \end{align}
    Subtracting \eqref{c1} from \eqref{c0} we get
    \begin{align}
        \mathcal{Z}^O(u)-\mathcal{Z}^D(u)  &  \ge \iint_{\mathbb{R}_{\ge 0}^2} \mathcal{Z}^D(r,T_1;z,s)(\mathcal{Z}^O(z,s;w,t)-\mathcal{Z}^D(z,s;w,t))\mathcal{Z}^D(w,t;r,T_2)dzdw\label{c21} \\ &  \ge \iint_{(0,c)^2} \mathcal{Z}^D(r,T_1;z,s)(\mathcal{Z}^O(z,s;w,t)-\mathcal{Z}^D(z,s;w,t))\mathcal{Z}^D(w,t;r,T_2)dzdw, \label{c2}
    \end{align}
where in the last line we have reduced the range of integration to $(0,c)^2$. This is possible as the integrand is nonnegative (recall $\mathcal{Z}^O(\cdot) \ge \mathcal{Z}^D(\cdot)$).  As $a,b\ge c$, by Lemma \ref{lem:cross} after canceling a common product,  with probability $1$, for every $z,w \in (0,c)$, we have
\begin{align*}
    & \mathcal{Z}^D(a,s;b,t)\left(\mathcal{Z}^O(z,s;w,t)-\mathcal{Z}^D(z,s;w,t)\right) \\ & \hspace{3cm}  \ge {\mathcal{Z}^D(z,s;w,t)\left(\mathcal{Z}^O(a,s;b,t)-\mathcal{Z}^D(a,s;b,t)\right)}.
\end{align*}
Multiplying $\mathcal{Z}^D(a,s;b,t)$ on both sides of \eqref{c21}-\eqref{c2} and
using the above inequality we get
\begin{equation}
    \label{c4}
    \begin{aligned}
        \mathcal{Z}^D(a,s;b,t)\left(\mathcal{Z}^O(u)-\mathcal{Z}^D(u)\right) &    \ge \left(\mathcal{Z}^O(a,s;b,t)-\mathcal{Z}^D(a,s;b,t)\right) \\ & \hspace{0.1cm} \cdot \int_0^c\int_0^{c} \mathcal{Z}^D(r,T_1;z,s)\mathcal{Z}^D(z,s;w,t)\mathcal{Z}^D(w,t;r,T_2)dzdw.
    \end{aligned}
\end{equation}
The quenched probability $p^{\xi}_u$ in \eqref{quen} when expressed in terms of partition functions becomes
\begin{align*}
   p^{\xi}_u & \le \mathbb{P}_{u}^{F,\xi}(X(r)>0 \mbox{ for all }r\in [T_1,T_2], X(s)<c, X(t)<c)  \\ & =\frac1{\mathcal{Z}^F(u)} \int_0^c\int_0^{c} \mathcal{Z}^D(r,T_1;z,s)\mathcal{Z}^D(z,s;w,t)\mathcal{Z}^D(w,t;r,T_2)dzdw 
\end{align*}
where the last line follows from Lemma \ref{lempre}.
Thus the second line on the right hand side of \eqref{c4} is at least $p^{\xi}_u\mathcal{Z}^F(u)$. We thus arrive at that with probability $1$ we have
\begin{equation*}
    \begin{aligned}
        \mathcal{Z}^D(a,s;b,t)\left(\mathcal{Z}^O(u)-\mathcal{Z}^D(u)\right) &    \ge p^{\xi}_u\mathcal{Z}^F(u)\cdot \left(\mathcal{Z}^O(a,s;b,t)-\mathcal{Z}^D(a,s;b,t)\right)
    \end{aligned}
\end{equation*}
for each fixed $a,b\ge c$ and $T_1<s<t<T_2$. Using the continuity of these processes (Lemma \ref{cont}(a)) we may get probability $1$ event where  for all $e\in \mathcal{R}_c$ we have \eqref{equnic}. This completes the proof.
\end{proof}
We can now give  a uniform comparison result between half-space and full-space KPZ sheets. 
\begin{corollary}\label{cor:unic} Adopt the notations and assumptions of Proposition \ref{unic}. Almost surely, on the event $\{p^{\xi}_u>0\}$,  we have
\begin{align}\label{i5}
    \sup_{e\in \mathcal{R}_c}\left|\mathcal{H}^H(e)-\mathcal{H}^F(e)\right| \le \log(1+\gamma^{\xi}_u/p^{\xi}_u)-\log(p^{\xi}_u)
\end{align}
where $\gamma^{\xi}_u:=(\mathcal{Z}^H(u)-\mathcal{Z}^D(u))/\mathcal{Z}^F(u)$.
\end{corollary}
\begin{proof} By Lemma~\ref{lempre},
\begin{align*}
    \frac{\mathcal{Z}^D(u)}{\mathcal{Z}^F(u)}=\mathbb{P}_{u}^{F,\xi}(X(t)>0 \mbox{ for all }t\in [T_1,T_2]) \ge p^{\xi}_u.
\end{align*}
Thus,
\begin{align}\label{i2}
    \frac{\mathcal{Z}^F(u)-\mathcal{Z}^D(u)}{\mathcal{Z}^F(u)}\le 1-p^{\xi}_u.
\end{align}
When $O=F$, on the event $\{p^{\xi}_u>0\}$, \eqref{equnic} entails
\begin{align*}
   \mathcal{Z}^D(e) \ge \frac{p^\xi_u \cdot \mathcal{Z}^F(u)\cdot \mathcal{Z}^F(e)}{\mathcal{Z}^F(u)-\mathcal{Z}^D(u)+p^{\xi}_u\mathcal{Z}^F(u)}.
\end{align*}
On the event $\{p^{\xi}_u>0\}$, by Lemma \ref{cont}(d), the right hand side of the above equation is strictly positive simultaneously for every $e\in \mathcal{R}_c$. Thus on the event $\{p^{\xi}_u>0\}$, we may divide \eqref{equnic} by $\mathcal{Z}^D(e)\mathcal{Z}^F(u)$ and take supremum over $e\in \mathcal{R}_c$ to obtain that almost surely
\begin{align*}
   \sup_{e\in \mathcal{R}_c}\frac{\mathcal{Z}^F(e)-\mathcal{Z}^D(e)}{\mathcal{Z}^D(e)}\le  \frac{\mathcal{Z}^F(u)-\mathcal{Z}^D(u)}{p^{\xi}_u\mathcal{Z}^F(u)} \le \frac{1-p^{\xi}_u}{p^{\xi}_u}
\end{align*}
where the second inequality follows from \eqref{i2}. Adding $1$ both sides of the above equation and taking logarithms leads to
\begin{align}\label{i3}
    \sup_{e\in \mathcal{R}_c} \left(\mathcal{H}^F(e)-\mathcal{H}^D(e)\right) \le -\log p^{\xi}_u.
\end{align}
When $O=H \in \{H_\alpha:\alpha \in \mathbb R\}$, on the event $\{p^{\xi}_u>0\}$, \eqref{equnic} becomes
\begin{align*}
   \sup_{e\in \mathcal{R}_c}\frac{\mathcal{Z}^H(e)-\mathcal{Z}^D(e)}{\mathcal{Z}^D(e)}\le  \frac{\mathcal{Z}^H(u)-\mathcal{Z}^D(u)}{p^{\xi}_u\mathcal{Z}^F(u)} =\frac{\gamma^{\xi}_u}{p^{\xi}_u}
\end{align*}
where the last equality follows from the definition of $\gamma^{\xi}_u$.
Adding $1$ both sides of the above equation and taking logarithms leads to
\begin{align}\label{i4}
    \sup_{e\in \mathcal{R}_c} \left(\mathcal{H}^H(e)-\mathcal{H}^D(e)\right) \le \log (1+\gamma^{\xi}_u/p^{\xi}_u).
\end{align}
Note the terms on left hand side of \eqref{i3} and \eqref{i4} are non-negative. \eqref{i5} thus follows from triangle inequality.
\end{proof}

\section{Proof of main results} \label{sec:prf}
In this section, we prove our main theorems. As mentioned in the introduction, the key step in our proof is a shift invariance result for half-space SHE coming from taking intermediate disorder limits of shift invariance identities in \cite{lou}.
\begin{proposition}[Shift invariance for Half-Space SHE] \label{shiftinv} Fix $\alpha\in \mathbb{R}$ and $s<t$. We have the following distributional equality as processes in $r$:
    \begin{align*}
   \big( \mathcal{Z}_{\alpha}^H(r,s;r,t)-\mathcal{Z}^D(r,s;r,t)\big)_{r\ge 0} \stackrel{d}{=} \big(\mathcal{Z}_{\alpha}^H(0,s;2r,t)\big)_{r\ge 0}.
\end{align*}
\end{proposition}

We remark that various other non-trivial  distributional identities can be shown using the results in \cite{lou}. We chose to present the one that suffices for our arguments.

\begin{proof}  Recall the half-space log-gamma polymer partition function $Z^H$ and symmetrized log-gamma polymer partition function $Z^S$ from Section \ref{sec:jtconv}. For every diagonal vertex $(j,j)$ and $(m,n)$ with $m\ge n \ge j$ we have 
    \begin{align}\label{eq:reflec_id_discrete}
        Z^H\big((j,j);(m,n)\big)=2Z^S\big((j,j);(m,n)\big)=2Z^S\big((j,j);(n,m)\big).
    \end{align}
    The first equality appears in Section 2.1 in \cite{bw22} and the second equality follows easily due to symmetry of weights.

Take integers $P<Q$ and write $p_k=(P+k,P-k)$ and $q_k=(Q+k,Q-k)$ for $k\in \mathbb{Z}_{\ge 0}$. Assume $2k<Q-P$. For a vertex $v=(v_1,v_2)$, let $v^{\mathsf{T}}=(v_2,v_1)$ denote the reflection of $v$ across the diagonal. Every path from $p_k$ to $q_k^{\mathsf{T}}$ visits the diagonal. 

Note that $Z_{\alpha}^H(p_k;q_k)-Z^D(p_k;q_k)$ is precisely sum over all paths which touches the diagonal. For $(j,j)$ with $P+k\le j\le Q-k$, let $A_k(j)$ be the sum of weights of all paths from $p_k$ to $(j,j)$ whose first diagonal visit is $(j,j)$, omitting the weight at $(j,j)$.  Then conditioning on the first visit we get
\begin{equation}
    \label{exeq}
    \begin{aligned}
    Z^H(p_k;q_k)-Z^D(p_k;q_k) & =\sum_{P+k\le j\le Q-k} A_k(j)Z^H\big((j,j);q_k\big)\\ & =2\sum_{P+k\le j\le Q-k} A_k(j)Z^S\big((j,j);q_k^\mathsf{T}\big)=2Z^S(p_k;q_k^{\mathsf{T}}).
\end{aligned}
\end{equation}
We now use shift invariance for half-space log-gamma recently proven in \cite{lou}. Fix $0\le k_1<\cdots<k_m$ with $2k_m<Q-P$. Write $U_k = [P + k, Q-k] \times [P-k, Q + k]$ and $V_k = U_k + (-k,k) =
[P, Q-2k] \times [P, Q + 2k]$. For increasing $k$, the horizontal intervals are nested decreasingly and
the vertical intervals increasingly in both families. The square $[P, Q]^2$ horizontally crosses the first
rectangle of either family. Thus the singleton layers meet the crossing and anchoring hypotheses of \cite[Theorem 3.13]{lou}, which gives the joint identity
\begin{align*}
    \big(Z^S(p_{k_j};q_{k_j}^{\mathsf{T}})\big)_{j=1}^m \stackrel{d}{=} \big(Z^S(p_{0};q_{2k_j}^{\mathsf{T}})\big)_{j=1}^m.
\end{align*}
\begin{figure}[h!]
    \centering
\includegraphics[width=1\linewidth]{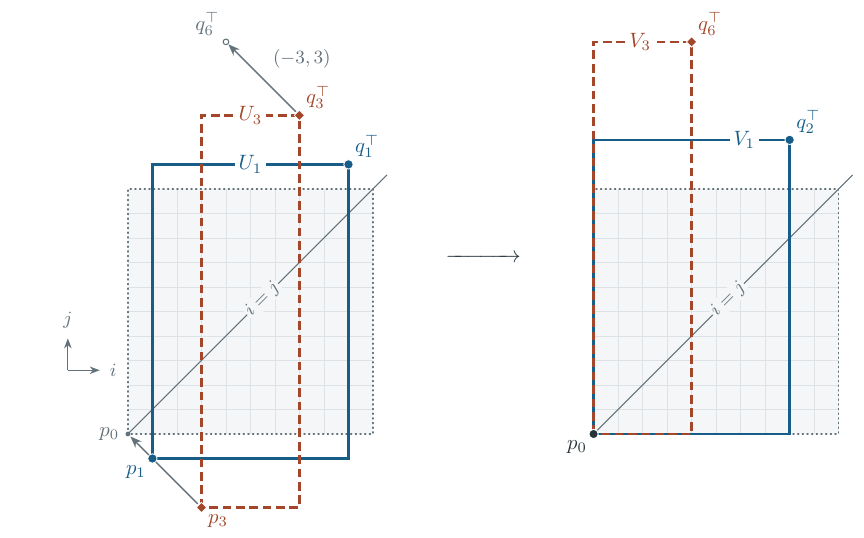}
    \caption{Shift invariance in half-space log-gamma polymer: $U_i$'s are boxes corresponding to $(p_i,q_i^{\mathsf{T}})$. They are shifted to  $V_i$'s which are boxes corresponding to $(p_0,q_{2i}^{\mathsf{T}})$.}\label{fshift}
\end{figure}
(See  Figure \ref{fshift} for an illustration of the shift invariance.)

Given \eqref{exeq}, the above leads to
\begin{align*}
    \big(Z^H(p_{k_j};q_{k_j})-Z^D(p_{k_j};q_{k_j})\big)_{j=1}^m \stackrel{d}{=} \big(Z^H(p_{0};q_{2k_j})\big)_{j=1}^m.
\end{align*}
Taking intermediate disorder scaling limit, in view of Theorem \ref{jtconv} we arrive at finite dimensional equality in distribution between $\big( \mathcal{Z}_{\alpha}^H(r,s;r,t)-\mathcal{Z}^D(r,s;r,t)\big)_{r\ge 0}$ and  $\big(\mathcal{Z}_{\alpha}^H(0,s;2r,t)\big)_{r\ge 0}$.  As the processes are continuous (Lemma \ref{cont}(a)), we have the desired equality since the law of a continuous process is determined by its finite dimensional distributions.
\end{proof}

\begin{proof}[Proof of Theorem \ref{main.t}] Fix a compact set $K\subset \mathbb{R}_\uparrow^4$. Get $B>1$ such that for all $(x,s;y,t)\in K$ we have $|x|,|y|,|s|,|t|\le B$. Let
    \begin{align}\label{rct1t2}
        r=\beta_TT^{2/3}/2, \quad 
        c=3\beta_TT^{2/3}/4, \quad T_1=-(B+1)T, \quad T_2=(B+1)T.
    \end{align}
Let $u=(r,T_1;r,T_2)$. Recall 
\begin{align*}
    p^{\xi}_u:=\mathbb{P}_u^{F,\xi}(0<X(t)<c\mbox{ for all }t\in [T_1,T_2]). 
\end{align*}
In \cite{das2024polymer}, the annealed and quenched laws of full-space polymers are studied in details. In particular, using \cite[Corollary 3.5]{das2024polymer} and translation invariance of full-space polymers we get that there are constants $C_1,C_2 \ge 1$ depending only on $B$ such that for all large enough $T$ we have
\begin{align*}
    \mathbb{P}\left\{ \mathbb{P}_{u}^{F,\xi}\left(\sup_{T_1\le t\le T_2}|X(t)-r| \ge \beta_TT^{2/3}/8\right)\ge C_1e^{-\beta_T^2/C_1}\right\}\le C_2e^{-\beta_T^3/C_2}.
\end{align*}
Since $\{\sup_{T_1\le t\le T_2}|X(t)-r| < \beta_TT^{2/3}/8\} \subset \{0<X(t)<c, \mbox{ for all }t\in [T_1,T_2]\}$, we have
 $\mathbb{P}_{u}^{F,\xi}\left(\sup_{T_1\le t\le T_2}|X(t)-r| < \beta_TT^{2/3}/8\right) \le p^{\xi}_u$. Thus the above equation implies
\begin{align*}
    \mathbb{P}\left\{ 1-p^{\xi}_u \ge C_1e^{-\beta_T^2/C_1}\right\}\le C_2e^{-\beta_T^3/C_2}
\end{align*}
which in turn implies $p^{\xi}_u \stackrel{p}{\to} 1$. By Proposition \ref{shiftinv} and translation invariance (in time), we have
\begin{align*}
    \mathcal{Z}_{\alpha}^H(u)-\mathcal{Z}^D(u) \stackrel{d}{=} \mathcal{Z}_\alpha^H(0,T_1;2r,T_2) \stackrel{d}{=} \mathcal{Z}_\alpha^H(2r,T_2-T_1).
\end{align*}
For the upper bound on the above quantity, we may replace $\alpha$ by $\min\{\alpha,0\}$. We use Proposition \ref{p:out} with $t\mapsto T_2-T_1$, $x_t\mapsto \beta_T(2(B+1))^{-2/3}$, $\mu_t \mapsto \min\{\mu_T,0\}(2(B+1))^{1/3}$.
It gives us that there exists $M(\e,B)>0$ such that  for all large enough $T$, with probability at least $1-\e$,
\begin{align*}
    \mathcal{Z}_\alpha^H(2r,T_2-T_1) \le \exp\left(MT^{1/3}-\frac{(B+1)T}{12}-\frac{\beta_T^2T^{1/3}}{4(B+1)}\right).
\end{align*}
Meanwhile, due to full space one-point tightness from \cite{acq}, enlarging $M$ if necessary, with probability at least $1-\e$ we have
\begin{align*}
    \mathcal{Z}^F(r,T_1;r,T_2) \ge \exp\left(-MT^{1/3}-\frac{(B+1)T}{12}\right).
\end{align*}
Thus for each $T$ large enough, with probability at least $1-2\e$,
\begin{align*}
    \frac{\mathcal{Z}_{\alpha}^H(u)-\mathcal{Z}^D(u)}{\mathcal{Z}^F(u)} \le \exp\left(2MT^{1/3}-\frac{\beta_T^2T^{1/3}}{4(B+1)}\right).
\end{align*}
As $\beta_T\to\infty$, we get $\gamma^\xi_u=\frac{\mathcal{Z}_{\alpha}^H(u)-\mathcal{Z}^D(u)}{\mathcal{Z}^F(u)} \stackrel{p}{\to} 0$. As $\beta_T\to \infty$, for large enough $T$, we have $e_T(K) \subset \mathcal{R}_c$ where $\mathcal{R}_c$ is defined in Proposition \ref{unic} with $c$ as in \eqref{rct1t2} and $e_T$ is defined in \eqref{etk}. Thus, in view of Corollary \ref{cor:unic}, we see that
\begin{align}\label{hfc}
    \sup_{(x,s;y,t)\in K} \left|\mathcal{H}^H\big(e_T(x,s;y,t)\big)-\mathcal{H}^F\big(e_T(x,s;y,t)\big)\right| \stackrel{p}{\to} 0.
\end{align}
By full-space KPZ equation convergence to directed landscape \cite[Theorem 1.6]{wu} and invariance
of the full-space sheet under a common spatial translation of both endpoints, we have
\begin{align*}
2^{1/3}T^{-1/3}\left[\mathcal{H}^F\big(e_T(x,s;y,t)\big)+\frac{T(t-s)}{24}\right] \stackrel{d}{\to} \mathcal{L}(x,s;y,t)
\end{align*}
in the topology of uniform convergence on compact sets of $\mathbb{R}_\uparrow^4$. Combining the previous two equations leads to the desired result.
\end{proof}

\begin{proof}[Proof of Theorem \ref{thm:2}] 
Let $b=c\beta_TT^{-1/3}>0$ and $d=\beta_TT^{2/3}$ and write
\begin{align}\label{deco}
    \mathcal{Z}_{-b}^H(d,0;d,Tt)=\mathcal{Z}_{-b}^H(d,0;d,Tt)-\mathcal{Z}^D(d,0;d,Tt)+\mathcal{Z}^D(d,0;d,Tt).
\end{align}
As in the proof of Theorem \ref{main.t}, we can compare $\mathcal{Z}^D$ with $\mathcal{Z}^F$ in the bulk using annealed and quenched tail estimates of polymer paths from \cite{das2024polymer}. Indeed, using \cite[Corollary 3.5]{das2024polymer} we have that $\mathcal{Z}^D(d,0;d,Tt)/\mathcal{Z}^F(d,0;d,Tt) \stackrel{p}{\to} 1$. In view of this, using one point limiting law for full-space KPZ equation from \cite{acq} it follows that
\begin{align}\label{atconv}
A_T:=A_T(t):=T^{-1/3}\left[\log\mathcal{Z}^D(d,0;d,Tt)+\frac{Tt}{24}\right] \stackrel{d}{\to} (t/2)^{1/3}\operatorname{TW}_{\operatorname{GUE}}.
\end{align}
Let us set
\begin{align*}
B_T(c):=T^{-1/3}\left[\log\big(\mathcal{Z}_{-b}^H(d,0;d,Tt)-\mathcal{Z}^D(d,0;d,Tt)\big)+\frac{Tt}{24}\right].
\end{align*}
Recall $X_T$ from the statement of the theorem. In view of the decomposition \eqref{deco} we have
\begin{align}\label{ineqf}
    0 \le X_T - \max\{A_T,B_T(c)\} \le T^{-1/3}\log 2.
\end{align}
By Proposition \ref{shiftinv} we have $ \mathcal{Z}_{-b}^H(d,0;d,Tt)-\mathcal{Z}^D(d,0;d,Tt)\stackrel{d}{=} \mathcal{Z}_{-b}^H(2d,Tt)$. We may thus appeal to Proposition \ref{gauss} to get limiting distributions for $B_T(c)$. Indeed, by Proposition \ref{gauss} when $t\ge\frac{3}{c}$, we have
\begin{align}\label{btconv}
\frac{B_T(c)-\frac{c}{2}(ct-4)\beta_T^2}{\sqrt{(ct-2)\beta_T}} \stackrel{d}{\to} N(0,1).
\end{align}

When $t<4/c$, choose $c'\in (\max\{c,3/t\},4/t)$. From the above convergence we get  that $B_T(c')/\beta_T^2 \stackrel{p}{\to} c'(c't-4)/2<0$, which in particular implies $B_T(c') \stackrel{p}{\to} -\infty$. Since $\mathcal{Z}_{-c\beta_TT^{-1/3}}^H$ is increasing in $c$ (see \eqref{zineq}), so is $B_T(c)$. So, $B_T(c) \stackrel{p}{\to} -\infty$. Thus, in view of \eqref{ineqf} $X_T-A_T \stackrel{p}{\to} 0$ for all $0<t<\frac{4}{c}$. In view of \eqref{atconv}, this leads to part~(a) of the theorem.

When $t>\frac{4}{c}$, $B_T(c)/\beta_T^2 \stackrel{p}{\to} c(ct-4)/2>0$. So, $B_T(c) \stackrel{p}{\to} +\infty$. Owing to \eqref{ineqf}, we thus have $X_T-B_T(c) \stackrel{p}{\to} 0$ for all $t>\frac{4}{c}$. In view of \eqref{btconv}, this leads to part~(b) of the theorem.

Finally when $\beta_T^{3/2}(t_T-4/c) \to \kappa$, Proposition \ref{gauss} yields
\begin{align*}
\frac{B_T(c)}{\sqrt{2\beta_T}} \stackrel{d}{\to} N\bigg(\frac{c^2\kappa}{2\sqrt{2}},1\bigg).
\end{align*}
Even with varying time $t_T$, it follows by the same arguments preceding \eqref{atconv} that $A_T(t_T)=O_p(1)$. Thus $A_T(t_T)/\sqrt{2\beta_T} \stackrel{p}\to 0$, appealing to \eqref{ineqf} again, gives us part~(c) of the theorem.
\end{proof}

\bibliographystyle{alpha}		
	\bibliography{main}

@article{gt24,
  author        = {Gu, Yu and Tao, Ran},
  title         = {Fluctuation exponents of the half-space {KPZ} at stationarity},
  journal       = {Journal of Functional Analysis},
  year          = {2026},
  volume        = {290},
  number        = {7},
  pages         = {111315},
  doi           = {10.1016/j.jfa.2025.111315},
  eprint        = {2410.01653},
  archivePrefix = {arXiv},
  primaryClass  = {math.PR}
}

@article{ds25,
  title={{The half-space KPZ line ensemble and its scaling limit}},
  author={Das, Sayan and Serio, Christian},
  journal={arXiv preprint arXiv:2506.07939},
  year={2025}
}

@article{georgiou2015ratios,
  author        = {Georgiou, Nicos and Rassoul-Agha, Firas and Sepp{\"a}l{\"a}inen, Timo and Yilmaz, Atilla},
  title         = {Ratios of partition functions for the log-gamma polymer},
  journal       = {The Annals of Probability},
  year          = {2015},
  volume        = {43},
  number        = {5},
  pages         = {2282--2331},
  doi           = {10.1214/14-AOP933},
  eprint        = {1303.1229},
  archivePrefix = {arXiv},
  primaryClass  = {math.PR}
}

@inproceedings{br3,
	title={Symmetrized random permutations},
	author={Baik, Jinho and Rains, Eric M},
	booktitle={Random matrix models and their applications},
    series={Math. Sci. Res. Inst. Publ.},
	volume={40},
	pages={1--19},
	year={2001}
}

@article{br1,
	title={Algebraic aspects of increasing subsequences},
	author={Baik, Jinho and Rains, Eric M},
	journal={Duke Math. J.},
	volume={109},
	number={1},
	pages={1--65},
	year={2001},
	publisher={Duke University Press}
}

@article{br01,
	title={The asymptotics of monotone subsequences of involutions},
	author={Baik, Jinho and Rains, Eric M},
	journal={Duke Math. J.},
	volume={109},
	number={2},
	pages={205--281},
	year={2001},
	publisher={Duke University Press}
}

@article{seppalainen2012scaling,
  author        = {Sepp{\"a}l{\"a}inen, Timo},
  title         = {Scaling for a one-dimensional directed polymer with boundary conditions},
  journal       = {The Annals of Probability},
  year          = {2012},
  volume        = {40},
  number        = {1},
  pages         = {19--73},
  doi           = {10.1214/10-AOP617},
  eprint        = {0911.2446},
  archivePrefix = {arXiv},
  primaryClass  = {math.PR}
}

@article{alberts2026green,
  title={{The Green’s function of the parabolic Anderson model and the continuum directed polymer}},
  author={Alberts, Tom and Janjigian, Christopher and Rassoul-Agha, Firas and Sepp{\"a}l{\"a}inen, Timo},
  journal={Stochastics and Partial Differential Equations: Analysis and Computations},
  pages={1--81},
  year={2026},
  publisher={Springer}
}

@article{akq2,
  title={The continuum directed random polymer},
  author={Alberts, Tom and Khanin, Konstantin and Quastel, Jeremy},
  journal={Journal of Statistical Physics},
  volume={154},
  number={1},
  pages={305--326},
  year={2014},
  publisher={Springer}
}

@article{CSZ17,
  author  = {Caravenna, Francesco and Sun, Rongfeng and Zygouras, Nikos},
  title   = {Polynomial chaos and scaling limits of disordered systems},
  journal = {J. Eur. Math. Soc. (JEMS)},
  volume  = {19},
  number  = {1},
  pages   = {1--65},
  year    = {2017},
  doi     = {10.4171/JEMS/660},
}

@article {akq,
    AUTHOR = {Alberts, Tom and Khanin, Konstantin and Quastel, Jeremy},
     TITLE = {The intermediate disorder regime for directed polymers in
              dimension {$1+1$}},
   JOURNAL = {Ann. Probab.},
  FJOURNAL = {The Annals of Probability},
    VOLUME = {42},
      YEAR = {2014},
    NUMBER = {3},
     PAGES = {1212--1256},
      ISSN = {0091-1798,2168-894X},
   MRCLASS = {60F05 (60K37 82D10)},
  MRNUMBER = {3189070},
MRREVIEWER = {Patr\'icia\ Gon\c calves},
       DOI = {10.1214/13-AOP858},
       URL = {https://doi.org/10.1214/13-AOP858},
}

@article{cq13,
  author    = {Corwin, Ivan and Quastel, Jeremy},
  title     = {Crossover distributions at the edge of the rarefaction fan},
  journal   = {The Annals of Probability},
  year      = {2013},
  volume    = {41},
  number    = {3A},
  pages     = {1243--1314},
  doi       = {10.1214/11-AOP725},
  eprint    = {1006.1338},
  archivePrefix = {arXiv},
  primaryClass  = {math.PR}
}

@article{bbap,
	title={Phase transition of the largest eigenvalue for nonnull complex sample covariance matrices},
	author={Baik, Jinho and Arous, G{\'e}rard Ben and P{\'e}ch{\'e}, Sandrine},
	journal={Ann. Probab.},
	volume={33},
	number={5},
	pages={1643--1697},
	year={2005},
	publisher={Institute of Mathematical Statistics}
}

@article{he2,
  title={{Boundary current fluctuations for the half-space ASEP and six-vertex model}},
  author={He, Jimmy},
  journal={Proc. London Math. Soc.},
  volume={128},
  number={2},
  pages={e12585},
  year={2024},
  publisher={Wiley Online Library}
}

@article {he1,
    AUTHOR = {He, Jimmy},
     TITLE = {Shift invariance of half space integrable models},
   JOURNAL = {Probab. Theory Related Fields},
  FJOURNAL = {Probability Theory and Related Fields},
    VOLUME = {194},
      YEAR = {2026},
    NUMBER = {1-2},
     PAGES = {541--611},
      ISSN = {0178-8051,1432-2064},
   MRCLASS = {82C23 (60K35 82C22)},
  MRNUMBER = {5008991},
MRREVIEWER = {Rinaldo\ Schinazi},
       DOI = {10.1007/s00440-025-01358-9},
       URL = {https://doi.org/10.1007/s00440-025-01358-9},
}

@article{zhang2,
  title={{TASEP in half-space}},
  author={Zhang, Xincheng},
  journal={arXiv preprint arXiv:2409.09974},
  year={2024}
}

@article{syed26,
  title  = {From the Parasymmetric to the Half-Space {Airy} Sheet},
  author = {Syed, Fardin},
  journal= {arXiv preprint arXiv:2612.06261},
  year = {2026}
}

@article{bbcs,
	title={{P}faffian {S}chur processes and last passage percolation in a half-quadrant},
	author={Baik, Jinho and Barraquand, Guillaume and Corwin, Ivan and Suidan, Toufic},
	journal={Ann. Probab.},
	volume={46},
	number={6},
	pages={3015--3089},
	year={2018},
	publisher={Institute of Mathematical Statistics}
}

@inproceedings{bbcs0,
	title={Facilitated exclusion process},
	author={Baik, Jinho and Barraquand, Guillaume and Corwin, Ivan and Suidan, Toufic},
	booktitle={The Abel Symposium},
	pages={1--35},
	year={2018},
	organization={Springer}
}

@article{halfairy,
  author        = {Dimitrov, Evgeni and Yang, Zongrui},
  title         = {Half-space {Airy} line ensembles},
  journal       = {Probability Theory and Related Fields},
  year          = {2026},
  doi           = {10.1007/s00440-026-01469-x},
  eprint        = {2505.01798},
  archivePrefix = {arXiv},
  primaryClass  = {math.PR}
}

@article{bcf,
  title={Free energy fluctuations for directed polymers in random media in 1+1 dimension},
  author={Borodin, Alexei and Corwin, Ivan and Ferrari, Patrik},
  journal={Commun. Pure Appl. Math.},
  volume={67},
  number={7},
  pages={1129--1214},
  year={2014},
  publisher={Wiley Online Library}
}

@article{wu0,
  title={Intermediate Disorder Regime for Half-Space Directed Polymers},
  author={Wu, Xuan},
  journal={Journal of Statistical Physics},
  volume={181},
  number={6},
  pages={2372--2403},
  year={2020},
  publisher={Springer}
}

@article{tw,
  title={{Level-spacing distributions and the Airy kernel}},
  author={Tracy, Craig A and Widom, Harold},
  journal={Communications in Mathematical Physics},
  volume={159},
  number={1},
  pages={151--174},
  year={1994},
  publisher={Springer}
}

@article{ferrari2026half,
  title={Half-space last passage percolation with inhomogeneous first row},
  author={Ferrari, Patrik L and Gernholt, Sabrina},
  journal={arXiv preprint arXiv:2610.21413},
  year={2026}
}

@article{dsy26,
title = {The pinned half-space {A}iry line ensemble},
author = {Dimitrov, E. and Serio, C. and Yang, Z.},
year = {2026},
journal = {arXiv preprint arXiv:2601.04546}
}

@article{sis,
	title={Fluctuations of the one-dimensional polynuclear growth model in half-space},
	author={Sasamoto, Tomohiro and Imamura, Takashi},
	journal={J. Stat. Phys.},
	volume={115},
	number={3},
	pages={749--803},
	year={2004},
	publisher={Springer}
}

@article{zhang,
  title={{Bulk Directed Landscape Convergence and Phase Transitions in Half-Space Models}},
  author={Zhang, Xinyi},
  journal={arXiv preprint arXiv:2602.23549},
  year={2026}
}

@article{dzhou,
  title={Curve separation in supercritical half-space last passage percolation},
  author={Dimitrov, Evgeni and Zhou, Zhengye},
  journal={arXiv preprint arXiv:2510.07508},
  year={2025}
}

@article{zhou,
  title={{Uniform convergence of Pfaffian point process to the Airy line ensemble}},
  author={Zhou, Zhengye},
  journal={Electronic Journal of Probability},
  volume={31},
  pages={1--27},
  year={2026},
  publisher={The Institute of Mathematical Statistics and the Bernoulli Society}
}

@article{ddy26,
  title={Pinning in non-critical half-space geometric last passage percolation},
  author={Das, Sayan and Dimitrov, Evgeni and Yang, Zongrui},
  journal={arXiv preprint arXiv:2603.24616},
  year={2026}
}

@article{kar85,
  title={Depinning by quenched randomness},
  author={Kardar, Mehran},
  journal={Phys. Rev. Lett.},
  volume={55},
  number={21},
  pages={2235},
  year={1985},
  publisher={APS}
}

@article{half1,
  title={{KPZ exponents for the half-space log-gamma polymer}},
  author={Barraquand, Guillaume and Corwin, Ivan and Das, Sayan},
  journal={Probab. Theory Relat. Fields},
  pages={1--131},
  year={2024},
  publisher={Springer}
}

@article{ds24,
  title={Convergence to stationary measures for the half-space log-gamma polymer},
  author={Das, Sayan and Serio, Christian},
  journal={J. Funct. Anal.},
volume = 289,
number = 4,
pages=110982,
  year={2025},
  publisher={Elsevier}
}

@inproceedings{hbigmac,
	title={Half-space {M}acdonald processes},
	author={Barraquand, Guillaume and Borodin, Alexei and Corwin, Ivan},
	booktitle={Forum of Mathematics, Pi},
	volume={8},
	year={2020},
	organization={Cambridge University Press}
}

@article{bigmac,
	title={Macdonald processes},
	author={Borodin, Alexei and Corwin, Ivan},
	journal={Probability Theory and Related Fields},
	volume={158},
	number={1},
	pages={225--400},
	year={2014},
	publisher={Springer}
}

@article{dov,
  title={The directed landscape},
  author={Dauvergne, Duncan and Ortmann, Janosch and Vir{\'a}g, B{\'a}lint},
  journal={Acta Mathematica},
  volume={229},
  number={2},
  pages={201--285},
  year={2022},
  publisher={Lehigh University Bethlehem, Penn., USA}
}

@article{dunlapsorensen24,
  title={Viscous shock fluctuations in {KPZ}},
  author={Dunlap, Alexander and Sorensen, Evan},
  journal={Communications in Mathematical Physics},
  volume={407},
  number={4},
  pages={63},
  year={2026},
  publisher={Springer}
}

@article{das2024polymer,
  title={Short- and long-time path tightness of the continuum directed random polymer},
  author={Das, Sayan and Zhu, Weitao},
  journal={Annales de l'Institut Henri Poincare (B) Probabilites et statistiques},
  volume={60},
  number={1},
  pages={343--372},
  year={2024},
  publisher={Institut Henri Poincar{\'e}}
}

@article{ks97,
  title={Brownian motion and stochastic calculus},
  author={Karatzas, Ioannis and Shreve, Steven E},
  journal={Graduate texts in mathematics},
  volume={113},
  year={1991}
}

@article{nz,
	title={Variants of geometric {RSK}, geometric {PNG}, and the multipoint distribution of the log-gamma polymer},
	author={Nguyen, Vu-Lan and Zygouras, Nikos},
	journal={International Mathematics Research Notices},
	volume={2017},
	number={15},
	pages={4732--4795},
	year={2017},
	publisher={Oxford University Press}
}

@article{bcd2,
	title={Fluctuations of the log-gamma polymer free energy with general parameters and slopes},
	author={Barraquand, Guillaume and Corwin, Ivan and Dimitrov, Evgeni},
	journal={Probability Theory and Related Fields},
	volume={181},
	number={1},
	pages={113--195},
	year={2021},
	publisher={Springer}
}

@article{bcr,
	title={{Log-gamma polymer free energy fluctuations via a Fredholm determinant identity}},
	author={Borodin, Alexei and Corwin, Ivan and Remenik, Daniel},
	journal={Communications in Mathematical Physics},
	volume={324},
	number={1},
	pages={215--232},
	year={2013},
	publisher={Springer}
}

@article{ims22,
  author        = {Imamura, Takashi and Mucciconi, Matteo and Sasamoto, Tomohiro},
  title         = {Solvable models in the {KPZ} class: Approach through periodic and free boundary {Schur} measures},
  journal       = {The Annals of Probability},
  year          = {2026},
  volume        = {54},
  number        = {1},
  pages         = {301--366},
  doi           = {10.1214/25-AOP1767},
  eprint        = {2204.08420},
  archivePrefix = {arXiv},
  primaryClass  = {math.PR}
}

@article{bcd1,
	title={Spatial tightness at the edge of {G}ibbsian line ensembles},
	author={Barraquand, Guillaume and Corwin, Ivan and Dimitrov, Evgeni},
	journal={Communications in Mathematical Physics},
	pages={1--78},
	year={2023},
	publisher={Springer}
}

@article{cosz,
	title={Tropical combinatorics and {W}hittaker functions},
	author={Corwin, Ivan and O’Connell, Neil and Sepp{\"a}l{\"a}inen, Timo and Zygouras, Nikolaos},
	journal={Duke Mathematical Journal},
	volume={163},
	number={3},
	pages={513--563},
	year={2014},
	publisher={Duke University Press}
}

@article{osz,
	title={Geometric {RSK} correspondence, {W}hittaker functions and symmetrized random polymers},
	author={O’Connell, Neil and Sepp{\"a}l{\"a}inen, Timo and Zygouras, Nikos},
	journal={Inventiones mathematicae},
	volume={197},
	number={2},
	pages={361--416},
	year={2014},
	publisher={Springer}
}

@article{yang,
  title={{Half-space KPZ equation from a class of nonlinear SPDEs}},
  author={Yang, Kevin},
  journal={arXiv preprint arXiv:2609.40352},
  year={2026}
}

@article{ito,
	title={When fast and slow interfaces grow together: connection to the half-space problem of the {K}ardar--{P}arisi--{Z}hang class},
	author={Ito, Yasufumi and Takeuchi, Kazumasa A},
	journal={Phys. Rev. E},
	volume={97},
	number={4},
	pages={040103},
	year={2018},
	publisher={APS}
}

@article{gld,
	title={Directed polymer near a hard wall and {KPZ} equation in the half-space},
	author={Gueudr{\'e}, Thomas and Le Doussal, Pierre},
	journal={EPL},
	volume={100},
	number={2},
	pages={26006},
	year={2012},
	publisher={IOP Publishing}
}

@article{kr,
	title={Large fluctuations of the {KPZ} equation in a half-space},
	author={Krajenbrink, Alexandre and Le Doussal, Pierre},
	journal={SciPost Physics},
	volume={5},
	number={4},
	pages={032},
	year={2018}
}

@article{bbc,
	title={Directed random polymers via nested contour integrals},
	author={Borodin, Alexei and Bufetov, Alexey and Corwin, Ivan},
	journal={Ann. Phys.},
	volume={368},
	pages={191--247},
	year={2016},
	publisher={Elsevier}
}

@article{bkld2,
	title={Half-space stationary {K}ardar--{P}arisi--{Z}hang equation},
	author={Barraquand, Guillaume and Krajenbrink, Alexandre and Le Doussal, Pierre},
	journal={J. Stat. Phys.},
	volume={181},
	number={4},
	pages={1149--1203},
	year={2020},
	publisher={Springer}
}

@article{cs1,
	title={Open {ASEP} in the weakly asymmetric regime},
	author={Corwin, Ivan and Shen, Hao},
	journal={Commun. Pure Appl. Math.},
	volume={71},
	number={10},
	pages={2065--2128},
	year={2018},
	publisher={Wiley Online Library}
}

@article{hai,
  title={Singular {SPDEs} in domains with boundaries},
  author={Gerencs{\'e}r, M{\'a}t{\'e} and Hairer, Martin},
  journal={Probab. Theory Relat. Fields},
  volume={173},
  pages={697--758},
  year={2019},
  publisher={Springer}
}

@article{bld1,
	title={{K}ardar--{P}arisi--{Z}hang equation in a half space with flat initial condition and the unbinding of a directed polymer from an attractive wall},
	author={Barraquand, Guillaume and Le Doussal, Pierre},
	journal={Phys. Rev. E},
	volume={104},
	number={2},
	pages={024502},
	year={2021},
	publisher={APS}
}

@article{bkld,
	title={Half-space stationary {K}ardar--{P}arisi--{Z}hang equation beyond the {B}rownian case},
	author={Barraquand, Guillaume and Krajenbrink, Alexandre and Le Doussal, Pierre},
	journal={J. Phys. A: Math. and Theor.},
	volume={55},
	number={27},
	year={2022},
	publisher={IOP Publishing}
}

@article{de,
	title={Delta-{B}ose gas on a half-line and the {K}ardar--{P}arisi--{Z}hang equation: boundary bound states and unbinding transitions},
	author={De Nardis, Jacopo and Krajenbrink, Alexandre and Le Doussal, Pierre and Thiery, Thimoth{\'e}e},
	journal={J. Stat. Mech.},
	volume={2020},
	number={4},
	pages={043207},
	year={2020},
	publisher={IOP Publishing}
}

@article{bz19b,
	title={Point-to-line polymers and orthogonal {W}hittaker functions},
	author={Bisi, Elia and Zygouras, Nikos},
	journal={Transactions of the American Mathematical Society},
	volume={371},
	number={12},
	pages={8339--8379},
	year={2019}
}

@article{vic,
  title={Pinning, diffusive fluctuations, and {Gaussian} limits for half-space directed polymer models},
  author={Ginsburg, Victor},
  journal={Electron. J. Probab.},
  volume={29},
  pages={1--34},
  year={2024},
  publisher={The Institute of Mathematical Statistics and the Bernoulli Society}
}

@article{dz23,
  title={The half-space log-gamma polymer in the bound phase},
  author={Das, Sayan and Zhu, Weitao},
  journal={Commun. Math. Phys.},
  volume={405},
  number={8},
  pages={184},
  year={2024},
  publisher={Springer}
}

@article{wu,
  title={{The KPZ equation and the directed landscape}},
  author={Wu, Xuan},
  journal={The Annals of Probability},
  volume={54},
  number={3},
  pages={1212--1257},
  year={2026},
  publisher={Institute of Mathematical Statistics}
}

@article{lou,
  title={Invariance in half-space last passage percolation and directed polymers},
  author={Lou, Yunhao},
  journal={arXiv preprint arXiv:2610.37694},
  year={2026}
}

@article{par2,
	title={Positive random walks and an identity for half-space {SPDE}s},
	author={Parekh, Shalin},
	journal={Electron. J. Probab.},
	volume={27},
	pages={1--47},
	year={2022}
}

@article{bbcw,
	title={Stochastic six-vertex model in a half-quadrant and half-line open asymmetric simple exclusion process},
	author={Barraquand, Guillaume and Borodin, Alexei and Corwin, Ivan and Wheeler, Michael},
	journal={Duke Math. J.},
	volume={167},
	number={13},
	pages={2457--2529},
	year={2018},
	publisher={Duke University Press}
}

@article{bw22,
  title={An identity in distribution between full-space and half-space log-gamma polymers},
  author={Barraquand, Guillaume and Wang, Shouda},
  journal={International Mathematics Research Notices},
  volume={2023},
  number={14},
  pages={11877--11929},
  year={2023},
  publisher={Oxford University Press}
}

@article{dauvergne2026directed,
  title={The directed landscape in half-space},
  author={Dauvergne, Duncan and Zhang, Lingfu},
  journal={arXiv preprint arXiv:2604.10020},
  year={2026}
}

@article{ps02,
    AUTHOR = {Pr\"{a}hofer, M. and Spohn, H.},
     TITLE = {Scale invariance of the {PNG} droplet and the {A}iry process},
   JOURNAL = {J. Statist. Phys.},
  FJOURNAL = {Journal of Statistical Physics},
    VOLUME = {108},
      YEAR = {2002},
    NUMBER = {5--6},
     PAGES = {1071--1106},
      NOTE = {Dedicated to David Ruelle and Yasha Sinai on the occasion of
              their 65th birthdays},
      ISSN = {0022-4715},
   MRCLASS = {82C05 (82C41)},
  MRNUMBER = {1933446},
MRREVIEWER = {Andreas Degenhard},
       DOI = {10.1023/A:1019791415147},
       URL = {https://doi.org/10.1023/A:1019791415147},
}

@article{par19,
  title={The {KPZ} limit of {ASEP} with boundary},
  author={Parekh, Shalin},
  journal={Communications in Mathematical Physics},
  volume={365},
  number={2},
  pages={569--649},
  year={2019},
  publisher={Springer}
}

@article{cgh,
	title={{KPZ} equation correlations in time},
	author={Corwin, Ivan and Ghosal, Promit and Hammond, Alan},
	journal={Ann. Probab. },
	volume={49},
	number={2},
	pages={832 - 876},
	year={2021},
	publisher={Institute of Mathematical Statistics}
}

@article{acq,
  title={Probability distribution of the free energy of the continuum directed random polymer in 1+ 1 dimensions},
  author={Amir, Gideon and Corwin, Ivan and Quastel, Jeremy},
  journal={Communications on pure and applied mathematics},
  volume={64},
  number={4},
  pages={466--537},
  year={2011},
  publisher={Wiley Online Library}
}

@article{barraquand2023stationary,
  title={{Stationary measures for the log-gamma polymer and KPZ equation in half-space}},
  author={Barraquand, Guillaume and Corwin, Ivan},
  journal={The Annals of Probability},
  volume={51},
  number={5},
  pages={1830--1869},
  year={2023},
  publisher={Institute of Mathematical Statistics}
}

\end{document}